%% file: main.tex
\RequirePackage{xcolor}
\documentclass[journal,twoside,web]{ieeecolor}
\usepackage{generic}
\usepackage{amsmath,amssymb,amsfonts,mathtools}
\usepackage{graphicx,cite,balance}
\usepackage{booktabs,placeins}

\makeatletter
\let\ps@titlepagestyle\ps@headings
\makeatother
\usepackage[hidelinks]{hyperref}
\newtheorem{theorem}{Theorem}
\newtheorem{proposition}{Proposition}
\newtheorem{remark}{Remark}
\newtheorem{assumption}{Assumption}
\newcommand{\R}{\mathbb{R}}
\newcommand{\cJ}{\mathcal J}
\hypersetup{pdftitle={Asymptotically Optimal Sampling Grids for Bilinear Control Systems with Application to Open Quantum Systems},
pdfauthor={Leonardo J. Colombo, Asier Ibeas, and Pedro Balaguer}}
\begin{document}
\title{Asymptotically Optimal Sampling Grids for Bilinear Control Systems with Application to Open Quantum Systems}
\author{\mbox{Leonardo~J.~Colombo, Asier~Ibeas, and Pedro~Balaguer}%
\thanks{L. J. Colombo is with the Centre for Automation and Robotics (CSIC-UPM), 28500 Arganda del Rey, Madrid, Spain (e-mail: leonardo.colombo@car.upm-csic.es).}%
\thanks{A. Ibeas is with the Department of Telecommunications and Systems Engineering, Universitat Aut\`onoma de Barcelona, Bellaterra, Spain (e-mail: asier.ibeas@uab.cat).}%
\thanks{P. Balaguer is with the Department of Industrial Systems Engineering and Design, Universitat Jaume I, Castell\'o de la Plana, Spain (e-mail: pbalague@uji.es).}
\thanks{The work of L. J. Colombo was supported by Grant PID2022-137909NB-C21 funded by MCIN/AEI/10.13039/501100011033. The work of A. Ibeas and P. Balaguer was supported by the R+D+I project PID2024-161942NB-I00 funded by MICIU/AEI/10.13039/501100011033/ and FEDER/UE.} \endgraf}
\maketitle

\begin{abstract}
We study asymptotically optimal sampling grids for
multivariable bilinear systems with piecewise-constant
controls on at most $N$ intervals. Near a smooth interior
minimizer, under second order coercivity and a
nondegeneracy condition on the control derivative,
near optimal grids refine endogenously with maximum
cell length $O(N^{-2/3})$. Their cell densities converge
strongly in $L^1$ to a density proportional to the
cube root of the squared control derivative weighted
by the local part of the reduced Hessian.
This density determines the sharp leading coefficient
of the $N^{-2}$ excess cost. Under joint regularity
and coercivity, these results extend to free terminal
time. Finite bang-bang optima admit exact
representations, and we establish local switching time
stability on prescribed patterns.
For Hamiltonian controlled Lindblad systems with
fixed dissipators, each constant pulse generates an
exact completely positive, trace-preserving map.
Numerical experiments for a dissipative qubit support
the predicted asymptotic law and provide evidence
consistent with the second order coercivity assumptions.
\end{abstract}

\section{Introduction}

When a controller can update its input only a finite number
of times, both the applied amplitudes and their update times
become design variables. Their optimal allocation depends
not only on the variation of the continuous optimal control
$u^*$ but also on the resulting state trajectory and accumulated
cost. This problem is particularly relevant to dissipative
quantum systems driven by coherent pulses, where sampling
instants specify field updates rather than state measurements.
Geometric optimal control of dissipative two-level systems
includes minimum time and energy minimization problems
\cite{Bonnard2009,BonnardCaillauCots2011}, while the bilinear
Bloch representation has been exploited in quantum purity
control \cite{Clark2017,Clark2020}.

Joint optimization of amplitudes and interval lengths
is well established in control parameterization and
time scaling methods
\cite{Teo1999,Teo2005,Li2006,Loxton2012,Lin2014}.
Sampled-data optimal control provides Pontryagin
conditions, linear quadratic Riccati formulations, and
convergence results on refining prescribed partitions
\cite{Bourdin2016,Bourdin2017,Bourdin2024}.
Hamiltonian matching at a free interior node
\cite{BourdinDhar2019} characterizes stationarity with
respect to that node, but not the asymptotic
distribution of the nodes.

The closest precedent is Bini and Buttazzo
\cite{Bini2014}, who established the asymptotic
optimality of a sampling density proportional to
$|\dot u^*|^{2/3}$ for the first order linear quadratic
regulator and investigated higher order systems
numerically. Related results concern adaptive
approximation of prescribed signals
\cite{DarBruckstein2019} and free-final time
linear quadratic control \cite{Balaguer2021}.
Nonlinear extensions include Koopman-based
formulations \cite{IbeasKoopman2026} and scalar
bilinear quadratic problems with free final time
\cite{IbeasControlo2026}.
The question addressed here is why a local
approximation law governs grids minimizing the
full multivariable bilinear control objective,
despite its temporal coupling.

We work locally near a smooth interior minimizer $u^*$
with reference trajectory $x^*$ and terminal time $T^*$,
allowing terminal penalties but not hard endpoint constraints
in the smooth case. Eliminating the state from the Bolza
objective $J(u,T)$ defines the reduced cost
$\cJ(u)=J(u,T^*)$. We assume a second order expansion
in $L^2$ with a coercive Hessian $L=M_G+K$, where
$(M_Gw)(t)=G(t)w(t)$ for a uniformly positive definite
matrix field $G$, and $K$ is compact and self-adjoint.
For bilinear dynamics, $G(t)=\ell_{uu}(x^*(t),u^*(t))$,
where $\ell_{uu}$ is the Hessian of the running cost
with respect to the control. For quadratic tracking,
$G=R$, the control weight matrix. Although $G$ is
positive definite, coercivity of the full Hessian $L$
depends also on the state mediated contribution $K$.

Define $q(t)=\dot u^*(t)^\top G(t)\dot u^*(t)$ and
$Z=\int_0^{T^*}q(t)^{1/3}\,dt$.
Assume that $q$ is bounded away from zero.
For any sampled sequence with at most $N$ arcs whose
cost differs from the local sampled infimum by $o(N^{-2})$,
let $\pi_N$ denote its reduced grid, with $n_N$ maximal
constant control arcs. We prove that its maximum cell
length satisfies $|\pi_N|=O(N^{-2/3})$ and $n_N/N\to1$,
without imposing mesh refinement.
The empirical measures assigning equal mass to one point
per arc converge weakly to $\sigma^*(t)\,dt$, where
$\sigma^*=q^{1/3}/Z$, and the corresponding cellwise
densities converge strongly in $L^1$.
The local excess cost is $Z^3/(24N^2)+o(N^{-2})$.
A Schur complement reduction extends these results to an
interior free terminal time under joint regularity and
coercivity, with $O(N^{-1})$ convergence of both the
normalized controls and the terminal times.

The main difficulty is that the reduced optimal control
problem is nonlocal, while the freedom in the sampling
times prevents mesh refinement from being assumed
a priori. Our analysis resolves both issues: compactness
of the state mediated Hessian contribution makes its
effect on the optimized sampling error asymptotically
negligible at leading order, and second order growth
forces refinement of near optimal reduced grids.
Consequently, a local density law governs the full
dynamic optimization problem. Beyond the convergence
rate, this provides a constructive characterization of
optimal pulse allocation: grids generated by quantiles
of the limiting density, with optimized amplitudes,
attain the same leading order cost as jointly optimized
free grids. The sharp coefficient also quantifies the
asymptotic performance loss imposed by a finite update
budget.

The bang-bang case exhibits a fundamentally different
structure: finite switching patterns admit exact
representations rather than a limiting sampling density.
Following switching time methods
\cite{Zhu2022,MaurerEtAl2005}, we establish local
sensitivity estimates on prescribed patterns, including
endpoint constraints under suitable regularity conditions,
without assuming automatic pattern identification.

For Hamiltonian controlled Lindblad systems with
fixed dissipators, each constant pulse generates
an exact completely positive, trace-preserving
map \cite{Lindblad1976}, separating pulse allocation
error from state integration error.
Complementing pulse amplitude optimization
\cite{Petruhanov2022,Petruhanov2023},
gate time optimization \cite{Pereira2024}, and
binary switching time optimization \cite{Fei2023},
our analysis characterizes the asymptotic allocation
of a finite coherent pulse budget and its
leading order cost.

Section~\ref{sec2} introduces the sampled formulation;
Sections~\ref{sec3} and~\ref{sec4} establish the smooth
and bang-bang results; Section~\ref{sec5} presents the
Lindblad computations, and Section~\ref{sec:conc} concludes.

\section{Bilinear optimal control with a free grid}\label{sec2}

\subsection{Continuous problem}

Consider the controlled bilinear system
\begin{equation}
 \dot x(t)=A(u(t))x(t)+b(u(t)), \qquad x(0)=x_0,
 \label{eq:bilinear}
\end{equation}
where $x(t)\in\R^n$, $u(t)\in U\subset\R^m$, and
\begin{equation}
 A(u)=A_0+\sum_{j=1}^{m}u_jA_j, \qquad
 b(u)=b_0+Bu.
 \label{eq:affine-data}
\end{equation}

Here $x_0,b_0\in\R^n$, $A_j\in\R^{n\times n}$ for
$j=0,\ldots,m$, and $B\in\R^{n\times m}$. The control set $U$ is
assumed nonempty and compact. Let $\mathcal T=\{T_{\mathrm f}\}$ in
the fixed-time case, and let $\mathcal T\subset(0,\infty)$ be a
prescribed interval in the free-time case. For each
$T\in\mathcal T$, define
\begin{equation*}
 \mathcal U(T):=
 \left\{u\in L^\infty(0,T;\R^m):
 u(t)\in U\ \text{for a.e. }t\right\}.
\end{equation*}
For every $u\in\mathcal U(T)$, system \eqref{eq:bilinear} has a unique
absolutely continuous solution, denoted by $x[u]$. When no confusion
is possible, we write $x(t)=x[u](t)$.

We consider a Bolza functional
\begin{equation}
 J(u,T)=\Phi(x(T),T)+\int_0^T \ell(x(t),u(t))\,dt,
 \label{eq:bolza}
\end{equation}

where $\ell:\R^n\times U\rightarrow\R$ and
$\Phi:\R^n\times\mathcal T\rightarrow\R$ are continuous. Optional
endpoint constraints are written as
\begin{equation*}
 \psi(x(T),T)=0, \qquad \eta(x(T),T)\leq0,
\end{equation*}
where
$\psi:\R^n\times\mathcal T\rightarrow\R^{r_{\mathrm e}}$ and
$\eta:\R^n\times\mathcal T\rightarrow\R^{r_{\mathrm i}}$ are
prescribed continuous maps, and the inequality is understood
componentwise. These conditions are omitted when no endpoint
constraints are imposed. Let $\mathfrak A$ denote the set of pairs
$(u,T)$ satisfying $T\in\mathcal T$,
$u\in\mathcal U(T)$, and the prescribed endpoint constraints. The
continuous-time optimal value is
\begin{equation*}
 V^\ast:=\inf_{(u,T)\in\mathfrak A}J(u,T).
\end{equation*}
Whenever an optimal pair $(u^\ast,T^\ast)\in\mathfrak A$ exists, one
has $V^\ast=J(u^\ast,T^\ast)$.

Quadratic state and control penalties are the principal case of
interest. The smooth case result below requires a coercive quadratic
expansion of the reduced cost with a specified operator structure.

For $N\geq1$, consider a possibly degenerate grid
\begin{equation}
 \pi_N=\{0=t_0\leq t_1\leq\cdots\leq t_N=T\},
 \, h_k=t_{k+1}-t_k,
 \label{eq:partition}
\end{equation}

and vectors
\begin{equation*}
 \begin{aligned}
 \boldsymbol v=(v_0,\ldots,v_{N-1})\in U^N,\,
 \boldsymbol h=(h_0,\ldots,h_{N-1})\in[0,\infty)^N,
 \end{aligned}
\end{equation*}
subject to $\sum_{k=0}^{N-1}h_k=T$. They induce the
piecewise-constant control
\begin{equation}
 u_N(t)=v_k,\qquad t\in[t_k,t_{k+1}),
 \label{eq:sampled-control-function}
\end{equation}
where the value assigned to $u_N$ at $t=T$ is irrelevant, since
controls that agree almost everywhere are identified.
Thus, the finite vectors $\boldsymbol v$ and $\boldsymbol h$
parametrize the piecewise-constant control function $u_N$, rather
than a different type of control object. The $k$th cell is called inactive if
$h_k=0$. After all inactive cells have been deleted, an interior node
is called redundant if its two adjacent control values coincide;
deleting such a node and merging the adjacent cells leaves $u_N$
unchanged almost everywhere. A representation is called reduced if it
has neither inactive cells nor redundant nodes. Its cells are then the
maximal constant-control arcs of $u_N$.

Let $\mathcal U_N(T)\subset\mathcal U(T)$ be the set of controls that
admit an $N$-cell representation of the form
\eqref{eq:sampled-control-function}. Equivalently,
$\mathcal U_N(T)$ consists of the piecewise-constant controls with at
most $N$ maximal constant-control arcs. Define
\begin{equation*}
 \begin{split}
 \mathfrak A_N:=\{(u,T)\in\mathfrak A:
                    u\in\mathcal U_N(T)\},\,
 V_N:=\inf_{(u,T)\in\mathfrak A_N}J(u,T).
 \end{split}
\end{equation*}
For a particular parameter vector, we also write
\begin{equation*}
 J_N(\boldsymbol v,\boldsymbol h,T):=J(u_N,T).
\end{equation*}
The inclusions
$\mathfrak A_N\subseteq\mathfrak A_{N+1}\subseteq\mathfrak A$
imply $V^\ast\leq V_{N+1}\leq V_N$. In an exactly $N$-cell parametrization, a shorter reduced
representation may be embedded by inserting inactive cells or by
subdividing an arc and assigning the same control value to the new
cells.

\subsection{Exact zero-order-hold transcription}

Introduce the homogeneous state
$z=\operatorname{col}(x,1)=(x^\top,1)^\top\in\R^{n+1}$ and the
augmented matrix $\mathcal A(v)\in\R^{(n+1)\times(n+1)}$

\begin{equation}
 \mathcal A(v)=
 \begin{bmatrix}
 A(v)&b(v)\\[1mm]
 0&0
 \end{bmatrix}.
 \label{eq:augmented-matrix}
\end{equation}

On a cell with constant control $u=v$, one has
$\dot z=\mathcal A(v)z$. Set $x_k:=x(t_k)$ and
$z_k:=z(t_k)=\operatorname{col}(x_k,1)$. The exact update over the
$k$th cell is

\begin{equation}
 z_{k+1}=\exp\!\big(h_k\mathcal A(v_k)\big)z_k.
 \label{eq:exact-flow}
\end{equation}

For the smooth-control analysis, we use in parallel the quadratic
tracking functional
\begin{equation}
\begin{aligned}
 \ell_{\mathrm q}(x,u)
 &=\frac12(x-x_{\mathrm d})^\top
 Q(x-x_{\mathrm d})\\
 &\quad+\frac12(u-u_{\mathrm d})^\top
 R(u-u_{\mathrm d}),\\
 \Phi_{\mathrm q}(x(T),T)
 &=\frac12(x(T)-x_{\mathrm T})^\top
 S(x(T)-x_{\mathrm T})+\varphi(T).
\end{aligned}
\label{eq:quadratic-functional}
\end{equation}
Here $x_{\mathrm d},x_{\mathrm T}\in\R^n$ and
$u_{\mathrm d}\in\R^m$ are fixed reference values,
$Q=Q^\top\succeq0$, $S=S^\top\succeq0$, and
$R=R^\top\succ0$. The function
$\varphi:\mathcal T\rightarrow\R$ is retained only when the terminal
time is free. The running cost is quadratic in the state and control,
but the control-to-state map and the reduced objective are generally nonlinear.

On an interval with constant control $u=v$, write
\begin{equation}
 \ell_{\mathrm q}(x,v)
 =\frac12z^\top\mathcal Q(v)z,
 \qquad
 \mathcal Q(v)=
 \begin{bmatrix}
 Q&-Qx_{\mathrm d}\\
 -x_{\mathrm d}^\top Q&c(v)
 \end{bmatrix},
 \label{eq:lifted-quadratic-cost}
\end{equation}
where
\begin{equation}
\begin{split}
 c(v)={}&x_{\mathrm d}^\top Qx_{\mathrm d}+(v-u_{\mathrm d})^\top R(v-u_{\mathrm d}).
\end{split}
\label{eq:quadratic-scalar-term}
\end{equation}
Define
\begin{equation}
 W(h,v)=\int_0^h
 e^{s\mathcal A(v)^\top}\mathcal Q(v)
 e^{s\mathcal A(v)}\,ds.
 \label{eq:arc-cost-matrix}
\end{equation}
The exact running cost over the $k$th interval is
\begin{equation}
 \int_{t_k}^{t_{k+1}}
 \ell_{\mathrm q}(x(t),v_k)\,dt
 =\frac12z_k^\top W(h_k,v_k)z_k.
 \label{eq:exact-arc-cost}
\end{equation}
For the Van Loan representation, let
\begin{equation}
 \exp\!\left(
 h\begin{bmatrix}
 -\mathcal A(v)^\top&\mathcal Q(v)\\
 0&\mathcal A(v)
 \end{bmatrix}\right)
 =
 \begin{bmatrix}
 F_{11}(h,v)&F_{12}(h,v)\\
 0&F_{22}(h,v)
 \end{bmatrix}.
 \label{eq:van-loan-blocks}
\end{equation}
Then
\begin{equation}
\begin{aligned}
 F_{11}(h,v)&=e^{-h\mathcal A(v)^\top},\quad 
 F_{22}(h,v)=e^{h\mathcal A(v)},\\
 W(h,v)&=F_{11}(h,v)^{-1}F_{12}(h,v).
\end{aligned}
\label{eq:van-loan-recovery}
\end{equation}
Consequently, the exact sampled quadratic functional is
\begin{equation}
\begin{split}
 J_{N,\mathrm q}(\boldsymbol v,\boldsymbol h,T)
 =\Phi_{\mathrm q}(x_N,T)+\frac12\sum_{k=0}^{N-1}
 z_k^\top W(h_k,v_k)z_k,
\end{split}
\label{eq:sampled-quadratic-functional}
\end{equation}
subject to \eqref{eq:exact-flow},
$z_0=\operatorname{col}(x_0,1)$,
$v_k\in U$, $h_k\geq0$,
$\sum_{k=0}^{N-1}h_k=T$, $T\in\mathcal T$, and any prescribed
endpoint constraints.  For this quadratic subclass, the finite-dimensional formulas reproduce
exactly the zero-order-hold state and running cost. No time-integration
approximation has been introduced at this analytical stage.

The following properties form the analytical baseline.

\begin{proposition}\label{prop:baseline-convergence}
Assume that the continuous problem has an optimal pair
$(u^\ast,T^\ast)\in\mathfrak A$ and that $u^\ast$ admits a
representative in $C([0,T^\ast];U)$. Let $\widehat u_N$ be its
left-endpoint uniform-grid zero-order-hold approximation, and suppose
that there exists $N_0\geq1$ such that
$(\widehat u_N,T^\ast)\in\mathfrak A_N$ for every $N\geq N_0$.
Suppose also that $\ell$ and $\Phi$ are locally Lipschitz on bounded
subsets of their domains. Then
\begin{equation}
 V_N\downarrow V^\ast.
 \label{eq:baseline-convergence}
\end{equation}
If, in addition, $u^\ast$ has bounded variation, then there is a
constant $C>0$, independent of $N$, such that
\begin{equation}
 0\leq V_N-V^\ast\leq \frac{C}{N},
 \qquad N\geq N_0.
 \label{eq:baseline-rate}
\end{equation}
\end{proposition}

\begin{proof}
Set $t_{k,N}=kT^\ast/N$ and define
$\widehat u_N(t):=u^\ast(t_{k,N})$,
$t\in[t_{k,N},t_{k+1,N})$.
If
\begin{equation*}
 \omega_{u^\ast}(\delta)
 :=
 \sup_{\substack{s,t\in[0,T^\ast]\\
                  \lvert t-s\rvert\leq\delta}}
 \lVert u^\ast(t)-u^\ast(s)\rVert
\end{equation*}
denotes the modulus of continuity of $u^\ast$, then
\begin{equation}
 \lVert\widehat u_N-u^\ast\rVert_{L^1(0,T^\ast)}
 \leq T^\ast\omega_{u^\ast}(T^\ast/N)
 \rightarrow0.
 \label{eq:zoh-L1-convergence}
\end{equation}
Let $x^\ast:=x[u^\ast]$ and
$\widehat x_N:=x[\widehat u_N]$. Since $U$ is compact and $A$ and
$b$ are affine in the control, the corresponding trajectories are
uniformly bounded on $[0,T^\ast]$. Subtracting the two state equations
and applying Gronwall's inequality therefore gives
\begin{equation}
 \lVert\widehat x_N-x^\ast\rVert_{L^\infty(0,T^\ast)}
 \leq C_x
 \lVert\widehat u_N-u^\ast\rVert_{L^1(0,T^\ast)},
 \label{eq:state-stability}
\end{equation}
where $C_x$ is independent of $N$. The local Lipschitz assumptions on
$\ell$ and $\Phi$ then imply
\begin{equation}
\begin{split}
 \bigl\lvert
 J(\widehat u_N,T^\ast)-J(u^\ast,T^\ast)
 \bigr\rvert\leq
 C_J\lVert\widehat u_N-u^\ast\rVert_{L^1(0,T^\ast)},
\end{split}
\label{eq:cost-stability}
\end{equation}
with $C_J$ independent of $N$. Since
$(\widehat u_N,T^\ast)\in\mathfrak A_N$ for $N\geq N_0$ and
$\mathfrak A_N\subseteq\mathfrak A$, one obtains
\begin{equation}
\begin{split}
 0\leq V_N-V^\ast
 &\leq J(\widehat u_N,T^\ast)-J(u^\ast,T^\ast)\rightarrow0.
\end{split}
\label{eq:value-sandwich}
\end{equation}
Together with $V_{N+1}\leq V_N$, this proves
\eqref{eq:baseline-convergence}.

If $u^\ast$ has bounded variation,
write $\operatorname{Var}_{I}(u^\ast)$ for the total variation of
$u^\ast$ over the closure of an interval $I$, computed with the same
norm on $\R^m$ as in the $L^1$-norm.
Then, on each uniform cell
$I_{k,N}=[t_{k,N},t_{k+1,N})$,
\begin{equation*}
 \int_{I_{k,N}}
 \lVert\widehat u_N(t)-u^\ast(t)\rVert\,dt
 \leq\frac{T^\ast}{N}
 \operatorname{Var}_{I_{k,N}}(u^\ast).
\end{equation*}
Summing over the cells yields
\begin{equation}
 \lVert\widehat u_N-u^\ast\rVert_{L^1(0,T^\ast)}
 \leq
 \frac{T^\ast
 \operatorname{Var}_{[0,T^\ast]}(u^\ast)}{N}.
 \label{eq:BV-approximation}
\end{equation}
Combining this estimate with \eqref{eq:cost-stability} and
\eqref{eq:value-sandwich} proves \eqref{eq:baseline-rate}.
\end{proof}

The recovery assumption is automatic when no hard endpoint
constraints are imposed. With endpoint constraints, exact feasibility
must be established separately. The same proof applies to any
admissible recovery sequence converging to $u^\ast$ in $L^1$, and the
rate in \eqref{eq:baseline-rate} follows whenever its $L^1$ error is
of order $N^{-1}$. For equality constraints, one possible route is a
local feasibility correction under a right-invertibility condition
for the linearized endpoint map, provided that the correction remains
compatible with the control constraints. Compactness arguments and
lower semicontinuity enter separately when proving attainment or
convergence of minimizers.

This comparison estimate need not give the sharp rate.
The convergence theory in \cite{Bourdin2024} applies to prescribed
partitions whose mesh tends to zero. The free-grid problem raises the
additional question of whether the reduced grids
associated with globally optimal sampled controls refine endogenously
as $N\rightarrow\infty$.

\begin{proposition}
\label{prop:finite-representation}
Let $(u^\ast,T^\ast)\in\mathfrak A$ be a globally optimal
continuous-time pair. Suppose that there exist an integer $M\geq1$,
nodes
\begin{equation}
 0=\tau_0<\tau_1<\cdots<\tau_M=T^\ast
 \label{eq:optimal-constant-arcs}
\end{equation}
and values $\bar v_i\in U$, $i=0,\ldots,M-1$, such that
\begin{equation}
 u^\ast(t)=\bar v_i
 \quad\text{for a.e. }t\in[\tau_i,\tau_{i+1}),
 \label{eq:optimal-piecewise-constant-control}
\end{equation}
with $\bar v_{i-1}\neq\bar v_i$ for $i=1,\ldots,M-1$. Then, for every
$N\geq M$, one has $u^\ast\in\mathcal U_N(T^\ast)$ and
$V_N=V^\ast$. Assume, in addition, that the globally optimal continuous-time pair is
unique in the following sense: every optimizer
$(\widetilde u,\widetilde T)\in\mathfrak A$ satisfies
$\widetilde T=T^\ast$ and $\widetilde u=u^\ast$ almost everywhere.
Then, for every $N\geq M$, any sampled pair
$(\widetilde u_N,\widetilde T_N)\in\mathfrak A_N$ attaining $V_N$
satisfies
\begin{equation*}
 \widetilde T_N=T^\ast,
 \qquad
 \widetilde u_N=u^\ast
 \quad\text{almost everywhere}.
\end{equation*}
After inactive cells are deleted and redundant nodes are removed, its
representation coincides with the $M$ maximal arcs in
\eqref{eq:optimal-constant-arcs} and
\eqref{eq:optimal-piecewise-constant-control},
up to the values assigned at the nodes.
\end{proposition}

\begin{proof}
The representation defined by \eqref{eq:optimal-constant-arcs} and
\eqref{eq:optimal-piecewise-constant-control} is reduced and has
exactly $M$ maximal constant-control arcs. Consequently,
$u^\ast\in\mathcal U_M(T^\ast)
 \subseteq\mathcal U_N(T^\ast)$, $N\geq M$.
Equivalently, in an exactly $N$-cell parametrization, it can be
embedded by inserting inactive cells or by subdividing its constant
arcs without changing their control values. Hence
$(u^\ast,T^\ast)\in\mathfrak A_N$ and
$V_N\leq J(u^\ast,T^\ast)=V^\ast$. Since $\mathfrak A_N\subseteq\mathfrak A$, the reverse inequality
$V^\ast\leq V_N$ also holds, and therefore $V_N=V^\ast$.

Finally, let $(\widetilde u_N,\widetilde T_N)$ attain $V_N$. It then
also attains $V^\ast$ over $\mathfrak A$. The uniqueness assumption
gives $\widetilde T_N=T^\ast$ and
$\widetilde u_N=u^\ast$ almost everywhere. Deleting inactive cells
and redundant nodes does not change the induced control. The
uniqueness of the maximal-arc representation of a piecewise-constant
control, up to its values at finitely many nodes, proves the final
claim.
\end{proof}

Define the Pontryagin Hamiltonian by
\begin{equation}
 H(x,p,u)
 =p^\top\big(A(u)x+b(u)\big)+\ell(x,u).
 \label{eq:Pontryagin-Hamiltonian}
\end{equation}

We use the minimization convention for the Hamiltonian. Assume that
$\ell$ and $\Phi$, and, whenever endpoint constraints are imposed,
$\psi$ and $\eta$, admit continuously differentiable extensions to
open neighborhoods of their domains.

Consider a sampled local minimizer parametrized by
$(\boldsymbol v,\boldsymbol t,T)$, where
$\boldsymbol t=(t_1,\ldots,t_{N-1})$,
$h_j=t_{j+1}-t_j$. Suppose that a constraint qualification holds for the active
endpoint constraints and for any additional smooth constraints
involving the free time variables, so that a normal KKT multiplier
system exists. Let $\lambda\in\R^{r_{\mathrm e}}$ and
$\mu\in\R^{r_{\mathrm i}}$ denote the endpoint multipliers. They
satisfy
\begin{equation*}
 \mu\geq0,
 \qquad
 \mu_i\eta_i(x_N,T)=0,
 \quad i=1,\ldots,r_{\mathrm i}.
\end{equation*}
The corresponding adjoint is the absolutely continuous function
$p:[0,T]\rightarrow\R^n$ satisfying
\begin{align}
 -\dot p(t)
 &=A(u_N(t))^\top p(t)
   +\nabla_x\ell(x(t),u_N(t)),\label{eq:sampled-adjoint}\\
 p(T)
 &=\nabla_x\Phi(x_N,T)
   +D_x\psi(x_N,T)^\top\lambda+D_x\eta(x_N,T)^\top\mu\nonumber.
\end{align}
The multiplier of the objective has been normalized to one; this is
the meaning of normality. If no endpoint constraints are imposed, the
terms containing $\lambda$ and $\mu$ are omitted. Both the state and
the adjoint are continuous at the grid nodes, although their
derivatives may have jumps there. The free-terminal-time
transversality condition is not needed for the interior-node result
below.
\begin{proposition}
\label{prop:free-node-stationarity}
Let $(\boldsymbol v,\boldsymbol t,T)$ be a local minimizer of the
finite-dimensional sampled problem satisfying the preceding
regularity and constraint-qualification assumptions. Suppose that,
for some $k\in\{1,\ldots,N-1\}$, the node $t_k$ is not prescribed a priori and no additional explicit
constraint involving $t_k$ is imposed apart from the ordering
constraints. If both adjacent cells have positive length, that is, $t_{k-1}<t_k<t_{k+1}$,
then \begin{equation}
 H\big(x(t_k),p(t_k),v_{k-1}\big)
 =H\big(x(t_k),p(t_k),v_k\big).
 \label{eq:Hamiltonian-matching}
\end{equation}
\end{proposition}

\begin{proof} After elimination of the state recursion \eqref{eq:exact-flow},
the terms of the finite-dimensional Lagrangian that contribute
to its derivative with respect to the free node $t_k$ are
collected in

\begin{equation}
\begin{split}
 \mathcal L_N
 ={}&J_N(\boldsymbol v,\boldsymbol h,T)
   +\lambda^\top\psi(x_N,T)+\mu^\top\eta(x_N,T),
\end{split}
\label{eq:reduced-sampled-Lagrangian}
\end{equation}

where the endpoint terms are omitted in the absence of endpoint
constraints. By hypothesis, no additional explicit constraint
depends on $t_k$, apart from the two adjacent ordering
constraints. Both are inactive at the point under consideration,
so their KKT multipliers vanish. Hence the partial derivative
of the full Lagrangian with respect to $t_k$ agrees with that
of the expression above.

Vary $t_k$ while keeping all other nodes, the terminal time, and the
control values fixed. Increasing $t_k$ lengthens the $(k-1)$st cell
and shortens the $k$th cell by the same amount. Therefore,
\begin{equation}
\begin{split}
 \frac{\partial\mathcal L_N}{\partial t_k}
 ={}&
 \ell\big(x(t_k),v_{k-1}\big)
 -\ell\big(x(t_k),v_k\big)\\
 &+p(t_k)^\top
 \bigl(
 f(x(t_k),v_{k-1})
 -f(x(t_k),v_k)
 \bigr),
\end{split}
\label{eq:switching-time-variation}
\end{equation}
where $f(x,u):=A(u)x+b(u)$.
By the definition \eqref{eq:Pontryagin-Hamiltonian}, this derivative
can be written as
\begin{equation}
\begin{split}
 \frac{\partial\mathcal L_N}{\partial t_k}
 ={}&H\big(x(t_k),p(t_k),v_{k-1}\big)-H\big(x(t_k),p(t_k),v_k\big).
\end{split}
\label{eq:switching-time-derivative}
\end{equation}
The strict inequalities
$t_{k-1}<t_k<t_{k+1}$ imply that the ordering constraints associated
with $t_k$ are inactive. KKT stationarity with respect to this free
variable therefore gives $\displaystyle{\frac{\partial\mathcal L_N}{\partial t_k}=0}$, which proves \eqref{eq:Hamiltonian-matching}. 

\end{proof}

If one of the adjacent cells is inactive, the corresponding ordering
constraint is active. In that case, KKT generally yields a one-sided
or complementarity condition rather than
\eqref{eq:Hamiltonian-matching}. If both adjacent cells have positive length and $v_{k-1}=v_k$, then $t_k$ is a
redundant node according to the preceding definition, and
\eqref{eq:Hamiltonian-matching} holds identically. Hence the
stationarity condition is informative precisely at strict,
nonredundant interior nodes.

Proposition~\ref{prop:finite-representation} establishes exact
representability and equality of optimal values, not numerical
recovery by an arbitrary solver. Stable recovery of the switching
times requires additional uniqueness and nondegeneracy assumptions
and will be treated in the regular bang-bang analysis.
Proposition~\ref{prop:free-node-stationarity} is the free-sampling
stationarity condition of \cite{BourdinDhar2019}. These baseline facts
do not characterize the smooth large-$N$ case.

\section{Asymptotic distribution of free sampling times}\label{sec3}

\subsection{Local setting}

We first fix the terminal time $T=T^*>0$. Let
$X=L^2(0,T^*;\R^m)$, with its usual inner product
$\langle\cdot,\cdot\rangle$ and norm $\|\cdot\|_2$, and let
$\cJ(u)=J(u,T^*)$ denote the cost after elimination of the state.
In this subsection and the fixed-time result below, terminal
penalties are allowed, but no hard endpoint constraints are
imposed. This distinction matters: a cellwise projection need not
preserve a terminal equality.

\begin{assumption}\label{ass:regularity}

The reference control $u^*\in C^2([0,T^*];\R^m)$ is a local
minimizer and its range is contained in the interior of $U$.
The reduced cost admits the expansion
\[
 \cJ(u^*+w)-\cJ(u^*)
 =\tfrac12\langle Lw,w\rangle+o(\|w\|_2^2)
\]
as $\|w\|_2\rightarrow0$ through admissible perturbations.
Here $L$ is a bounded self-adjoint operator on $X$.

\end{assumption}

The expansion is an assumption in the $L^2$ topology, not merely
a second directional derivative along smooth controls. This is
relevant for sampled controls, since a perturbation can be small
in $L^2$ without being small on every cell. For the quadratic
tracking cost in \eqref{eq:quadratic-functional}, the expansion
follows from the smooth control-to-state map on a fixed finite
horizon and stationarity of the interior optimum. Indeed, the
bilinear state equation defines a smooth map from $L^2$ into
$C([0,T^*];\R^n)$ locally, by its integral equation and the
embedding $L^2\subset L^1$ on a finite interval.

\begin{assumption}\label{ass:sosc}

There exist $\alpha,g_0>0$, a symmetric Lipschitz matrix field
$G:[0,T^*]\rightarrow\R^{m\times m}$, and a compact self-adjoint
operator $K:X\rightarrow X$ such that
\[
 G(t)\succeq g_0 I,\qquad
 \langle Lw,w\rangle\geq\alpha\|w\|_2^2
 \quad(w\in X).
\]

The quadratic term in Assumption~\ref{ass:regularity} admits
the decomposition
\begin{equation}
\begin{aligned}
 \langle Lw,w\rangle
 &=\int_0^{T^*} w(t)^{\mathsf T}G(t)w(t)\,dt
   +\langle Kw,w\rangle ,
\end{aligned}
\label{eq:reduced-hessian}
\end{equation}
for every $w\in X$. Equivalently, $L=M_G+K$, where
$(M_Gw)(t)=G(t)w(t)$. When $\cJ$ admits a twice
Fr\'echet differentiable extension to an open neighbourhood
of $u^*$ in $X$, $L$ represents its Hessian at $u^*$.

\end{assumption}

For twice continuously differentiable running and terminal costs, we identify the local
and nonlocal terms in the reduced Hessian at $u^*$. Write $f(x,u)=A(u)x+b(u)$, let $x^*$ and
$p^*$ be the reference state and normal adjoint, and let $y_w$
solve the linearized state equation
\[
 \dot y_w=A(u^*)y_w+f_u(x^*,u^*)w,\qquad y_w(0)=0.
\]
When $\cJ$ admits such a twice Fr\'echet differentiable extension,
as it does for the quadratic tracking cost in
\eqref{eq:quadratic-functional}, its Hessian at fixed $T=T^*$ is
given, with the convention of \eqref{eq:Pontryagin-Hamiltonian}, by
\[
\begin{aligned}
 D^2\cJ(u^*)[w,w]
 ={}&y_w(T^*)^{\mathsf T}\Phi_{xx}y_w(T^*)\\
 &+\int_0^{T^*}\!
 \bigl(y_w^{\mathsf T}H_{xx}y_w
       +2y_w^{\mathsf T}H_{xu}w\bigr)\,dt\\
 &+\int_0^{T^*}w^{\mathsf T}H_{uu}w\,dt ,
\end{aligned}
\]
where the derivatives of $H$ are evaluated at
$(x^*(t),p^*(t),u^*(t))$ and $\Phi_{xx}$ is evaluated at
$(x^*(T^*),T^*)$. Since $A(u^*)$ and $f_u(x^*,u^*)$ are bounded on $[0,T^*]$,
Gronwall's inequality gives
$\|y_w\|_{L^\infty}\leq C_0\|w\|_{L^2}$.
Substitution into the linearized state equation then yields
\[
 \|y_w\|_{H^1(0,T^*;\R^n)}
 \leq C_1\|w\|_{L^2(0,T^*;\R^m)},
\]
with $C_0$ and $C_1$ independent of $w$.
The map $w\mapsto y_w$ is bounded from $X$ to $H^1$ and hence
compact as a map into $L^2$; its terminal evaluation has finite
rank. For bounded coefficient matrices, the first two lines
therefore define a compact quadratic form on $X$. Since $f$ is
affine in $u$, the multiplication term is $G=H_{uu}=\ell_{uu}$.
In particular, $G=R$ for \eqref{eq:quadratic-functional},
even when the dynamics are bilinear. This identity does not make
the full Hessian equal to $R$, nor does $R\succ0$ alone imply
coercivity of the full Hessian.

\subsection{Cellwise projection and the optimized cost}

Let $\pi=\{0=t_0<\cdots<t_n=T^*\}$ be a partition with
positive cell lengths $h_k=t_{k+1}-t_k$, and put
$|\pi|=\max_k h_k$. Write $I_k=[t_k,t_{k+1})$ and let
$\mathcal P_0(\pi;\R^m)$ denote the space of controls constant
on each cell. We distinguish two operations. The projection
$P_\pi u^*$ is constructed from the known reference control on a
prescribed partition. By contrast, an optimal sampled control
minimizes $\cJ$ over its amplitudes and, in the free-grid problem,
over the partition as well.

Define $P_\pi$ as the orthogonal projection onto
$\mathcal P_0(\pi;\R^m)$ for the inner product
$\langle a,b\rangle_G=\langle M_Ga,b\rangle$. Its value on $I_k$
is
\[
 (P_\pi u^*)|_{I_k}
 =
 \left(\int_{I_k}G(t)\,dt\right)^{-1}
 \int_{I_k}G(t)u^*(t)\,dt .
\]
For a fine partition this control is admissible: on each cell
its distance from $u^*$ is $O(h_k)$, while the compact range of
$u^*$ has positive distance from the complement of
$\operatorname{int}U$. Convexity of $U$ is not required. Define

\begin{equation}
 q(t)=\dot u^*(t)^{\mathsf T}G(t)\dot u^*(t).
 \label{eq:q-density}
\end{equation}

Let $\tau_k=(t_k+t_{k+1})/2$. Taylor expansion of $u^*$ and
Lipschitz continuity of $G$ give
$(P_\pi u^*)|_{I_k}=u^*(\tau_k)+O(h_k^2)$, uniformly in $k$.
Since the integral of $(t-\tau_k)^2$ over $I_k$ is $h_k^3/12$,

\begin{equation}
 \int_{I_k}(u^*-P_{\pi}u^*)^{\mathsf T}
 G(t)(u^*-P_{\pi}u^*)\,dt
 =\frac{h_k^3}{12}q(\tau_k)+O(h_k^4).
 \label{eq:local-cell}
\end{equation}

To compare this projection error with the optimized cost, fix
$\delta>0$ sufficiently small that
\[
 \cJ(u)-\cJ(u^*)\geq
 \tfrac{\alpha}{4}\|u-u^*\|_2^2
 \quad\text{if }\|u-u^*\|_2\leq\delta
\]
for admissible $u$. Such a $\delta$ exists by
Assumptions~\ref{ass:regularity} and~\ref{ass:sosc}.
Denote by $V_\delta(\pi)$ the infimum of $\cJ$ over admissible
controls in $\mathcal P_0(\pi;\R^m)$ belonging to this closed
ball, and put $V_{\rm ref}=\cJ(u^*)$. On a sufficiently fine
fixed partition the infimum is attained for the continuous
Bolza cost of Section~II, by compactness of the admissible
amplitude vectors. The corresponding quadratic problem is

\begin{equation}
 \mathfrak E(\pi)=
 \min_{v\in\mathcal P_0(\pi;\R^m)}
 \frac12\big\langle L(v-u^*),\,v-u^*\big\rangle.
 \label{eq:hessian-best-approx}
\end{equation}

\begin{proposition}\label{prop:fixed-grid-local-cost}
Suppose that Assumptions~\ref{ass:regularity}
and~\ref{ass:sosc} hold and that $q(t)\geq q_0>0$. Along any
sequence of partitions with $|\pi|\rightarrow0$,
\begin{equation}
\begin{aligned}
 V_\delta(\pi)-V_{\rm ref}
 &=\mathfrak E(\pi)+o\!\left(\sum_k h_k^3\right)\\
 &=\frac1{24}\sum_k q(\tau_k)h_k^3
   +o\!\left(\sum_k h_k^3\right).
\end{aligned}
\label{eq:quasi-optimality}
\end{equation}
No bound on the ratio of the largest to the smallest cell is
required.
\end{proposition}

\begin{proof}
Write $e_\pi=P_\pi u^*-u^*$ and $a_\pi=\|e_\pi\|_2$.
By \eqref{eq:local-cell}, uniform positivity and boundedness of
$G$, and $q\geq q_0$, the quantity $a_\pi^2$ is bounded above
and below by positive multiples of $\sum_k h_k^3$ for fine
partitions. Here $\sum_k h_k^4\leq|\pi|\sum_k h_k^3$.

The normalized errors $e_\pi/a_\pi$ converge weakly to zero
in $X$. Indeed, for any $\phi\in X$, approximate $G^{-1}\phi$
in $L^2$ by cellwise constants $d_\pi$ on $\pi$. Such
approximations converge as $|\pi|\rightarrow0$, by density of
continuous functions. Weighted orthogonality gives
\[
 \frac{|\langle e_\pi,\phi\rangle|}{a_\pi}
 \leq \|\phi-M_Gd_\pi\|_2\rightarrow0.
\]
Compactness of $K$ then implies
\begin{equation}
 \|Ke_\pi\|_2=o(a_\pi),\qquad
 \langle Ke_\pi,e_\pi\rangle=o(a_\pi^2).
 \label{eq:nonlocal-remainder}
\end{equation}

Every control on $\pi$ can be written as $P_\pi u^*+d$ with
$d\in\mathcal P_0(\pi;\R^m)$. Since
$\langle M_Ge_\pi,d\rangle=0$, its quadratic cost satisfies
\[
\begin{aligned}
 \tfrac12\langle L(e_\pi+d),e_\pi+d\rangle
 \geq{}&\tfrac12\langle Le_\pi,e_\pi\rangle\\
 &-\|Ke_\pi\|_2\|d\|_2
       +\tfrac{\alpha}{2}\|d\|_2^2 .
\end{aligned}
\]
Minimizing the last two terms can improve the projection cost
by at most $\|Ke_\pi\|_2^2/(2\alpha)=o(a_\pi^2)$.
Conversely, $d=0$ is a competitor in \eqref{eq:hessian-best-approx}.
Thus $\mathfrak E(\pi)=\tfrac12\langle Le_\pi,e_\pi\rangle+o(a_\pi^2)$.

For the nonlinear problem, the admissible competitor $P_\pi u^*$
has excess cost $O(a_\pi^2)$. Quadratic growth therefore places
every minimizer on this grid at $L^2$ distance $O(a_\pi)$ from
$u^*$. Its Taylor remainder is consequently $o(a_\pi^2)$.
Let $u_\pi$ be a minimizer defining $V_\delta(\pi)$. Since
$u_\pi$ is piecewise constant on $\pi$, its quadratic term is
bounded below by $\mathfrak E(\pi)$. Hence
\[
 V_\delta(\pi)-V_{\rm ref}
 \geq \mathfrak E(\pi)-o(a_\pi^2).
\]
For the upper bound, use the admissible competitor $P_\pi u^*$.
Its quadratic term differs from $\mathfrak E(\pi)$ by
$o(a_\pi^2)$, as shown above, and its Taylor remainder is
also $o(a_\pi^2)$. This proves \eqref{eq:quasi-optimality}.
\end{proof}

\subsection{Free grids: refinement, density and value}

Put $c_{\mathrm{loc}}=1/24$. The normalization is now fixed by
\eqref{eq:local-cell} and the factor $1/2$ in the second-order
expansion of the cost. To see how the density enters, consider a partition with exactly
$N$ positive-length cells. Assign mass $1/N$ uniformly to each
cell, so that $\sigma_\pi(t)=1/(Nh_k)$ on $I_k$. Then
\[
 \frac{1}{N^2}\int_{I_k}
 \frac{q(\tau_k)}{\sigma_\pi(t)^2}\,dt
 = q(\tau_k)h_k^3.
\]
Summing over the cells gives the leading sum in \eqref{eq:quasi-optimality}, up to the
factor $c_{\rm loc}$. This motivates the following continuum
functional for a positive sampling density $\sigma$ of unit mass:

\begin{equation}
 \frac{c_{\mathrm{loc}}}{N^2}
 \int_0^{T^*}\frac{q(t)}{\sigma(t)^2}\,dt,
 \qquad
 \int_0^{T^*}\sigma(t)\,dt=1.
 \label{eq:density-functional}
\end{equation}
We minimize over measurable densities $\sigma>0$ almost everywhere
with unit mass, assigning the value $+\infty$ when
$q/\sigma^2$ is not integrable. Since $q$ is continuous and
bounded away from zero, the unique minimizer, up to equality
almost everywhere, is
\begin{equation}
 \sigma^*(t)=
 \frac{q(t)^{1/3}}
 {\displaystyle\int_0^{T^*}q(s)^{1/3}\,ds}.
 \label{eq:optimal-density}
\end{equation}
For a scalar problem with constant $G$, this reduces to the
Bini-Buttazzo law $\sigma^*\propto|\dot u^*|^{2/3}$
\cite{Bini2014}.

Indeed, writing $Z=\int_0^{T^*}q^{1/3}\,dt$, H\"older's
inequality applied to
$q^{1/3}=(q/\sigma^2)^{1/3}\sigma^{2/3}$
gives $\int q/\sigma^2\geq Z^3$, with equality precisely for
\eqref{eq:optimal-density}, up to equality almost everywhere.
We denote the unscaled functional by

\begin{equation}
 \mathfrak F(\sigma)=c_{\mathrm{loc}}
 \int_0^{T^*}\frac{q(t)}{\sigma(t)^2}\,dt,
 \qquad \int_0^{T^*}\sigma(t)\,dt=1.
 \label{eq:limit-functional}
\end{equation}

With $T=T^*$ and $\delta$ as in Section~III.B, let
$\mathcal U_N(T^*)$ denote the admissible controls on $[0,T^*]$
with at most $N$ constant arcs and free interior nodes. Define
\[
 V_{N,\delta}
 :=
 \inf_{\substack{u\in\mathcal U_N(T^*)\\
                  \|u-u^*\|_2\leq\delta}}
 \cJ(u).
\]
We use the reduced representation of Section~II: first discard
all zero-length intervals, then merge consecutive intervals
with the same control value. Let $n$ denote the number of
remaining arcs. Choose any tag $\xi_k\in[t_k,t_{k+1}]$ on
each reduced arc. The empirical measure and cell density are

\begin{equation}
 \mu_\pi=\frac1n\sum_{k=0}^{n-1}\delta_{\xi_k},
 \label{eq:empirical-measure}
\end{equation}
\begin{equation}
 \sigma_\pi(t)=\frac{1}{n h_k},\qquad t\in I_k.
 \label{eq:discrete-density}
\end{equation}
Here $\delta_{\xi_k}$ in \eqref{eq:empirical-measure}
denotes the Dirac probability measure concentrated at
$\xi_k$. Thus, for every continuous test function $\varphi$,
$\int \varphi(t)\,d\delta_{\xi_k}(t)=\varphi(\xi_k)$.
This notation is unrelated to the neighbourhood radius
$\delta$ in the definition of $V_{N,\delta}$.

Both measures have unit mass. For every continuous test function
$\varphi$ on $[0,T^*]$,
\[
 \left|\int\varphi\,d\mu_\pi
 -\int_0^{T^*}\varphi(t)\sigma_\pi(t)\,dt\right|
 \leq \omega_\varphi(|\pi|),
\]
where $\omega_\varphi$ is its modulus of continuity. Each cell
average differs from its tagged value by at most $\omega_\varphi(h_k)$
and enters with weight $1/n$.

We now state the main result of the paper. It characterizes
the asymptotic structure of near-optimal reduced grids,
establishing endogenous mesh refinement with a quantitative
bound, strong convergence of the associated cell densities,
and a sharp expansion of the local sampled optimal value.

\begin{theorem}\label{thm:target}
Under Assumptions~\ref{ass:regularity} and~\ref{ass:sosc},
suppose that $q(t)\geq q_0>0$ on $[0,T^*]$. Let $u_N$ be
admissible in the local ball, with at most $N$ arcs and
$\cJ(u_N)\leq V_{N,\delta}+o(N^{-2})$. If $\pi_N$ is its
reduced grid and $n_N$ its number of arcs, then
\begin{equation}
|\pi_N|=O(N^{-2/3}),
 \qquad n_N/N\rightarrow1,
 \label{eq:mesh-refinement}
\end{equation}
\begin{equation}
\begin{aligned}
 \mu_{\pi_N}&\rightharpoonup\sigma^*(t)\,dt,\\
 \|\sigma_{\pi_N}-\sigma^*\|_{L^1(0,T^*)}
 &\longrightarrow0,
\end{aligned}
\label{eq:weak-limit}
\end{equation}
and
\begin{equation}
 V_{N,\delta}-V_{\rm ref}
 =\frac{Z^3}{24N^2}+o(N^{-2}).
 \label{eq:sharp-value}
\end{equation}
\end{theorem}

\begin{proof}
First take the grid of $N$ quantiles of $\sigma^*$, so that each
cell has $\sigma^*$-mass $1/N$. Since $\sigma^*$ is bounded away
from zero, its mesh is $O(N^{-1})$. Set
\[
 b_k=\int_{I_k} q(t)^{1/3}\,dt .
\]
On any refining grid, positivity and uniform continuity give
\[
 q(\tau_k)h_k^3=b_k^3(1+o(1))
\]
uniformly in $k$. On the quantile grid $b_k=Z/N$.
Proposition~\ref{prop:fixed-grid-local-cost} therefore gives
\[
 V_{N,\delta}-V_{\rm ref}
 \leq Z^3/(24N^2)+o(N^{-2}).
\]
Quadratic growth now implies $\|u_N-u^*\|_2=O(N^{-1})$.

We next prove refinement without using a small-cell expansion
on a possibly large cell. If a subsequence retained a cell of
length at least $\varepsilon>0$, compactness of its endpoints
would, after further extraction, give a fixed subinterval of positive length contained in
those cells for all sufficiently large indices. On this
subinterval the $u_N$ are constant. Their strong $L^2$ limit
would therefore also be constant there, contrary to $q\geq q_0$.
Thus $|\pi_N|\rightarrow0$.

We may now apply \eqref{eq:quasi-optimality} on the actual
grids. Since $\cJ(u_N)\geq V_\delta(\pi_N)$,
\[
 \cJ(u_N)-V_{\rm ref}
 \geq \frac{1-o(1)}{24}\sum_k b_k^3 .
\]
Convexity and $\sum_k b_k=Z$ give
$\sum_k b_k^3\geq Z^3/n_N^2\geq Z^3/N^2$.
Comparison with the quantile upper bound proves
\eqref{eq:sharp-value}, $n_N/N\rightarrow1$, and
$n_N^2\sum_k b_k^3\rightarrow Z^3$.

Moreover, since $q(t)\geq q_0>0$, we have
$b_k\geq q_0^{1/3}h_k$ for every cell. Hence,
\[
 q_0|\pi_N|^3
 \leq q_0\sum_k h_k^3
 \leq \sum_k b_k^3
 =O(N^{-2}).
\]
Consequently, $|\pi_N|=O(N^{-2/3})$.

It remains to identify the distribution of the arcs. Set
$a_k=n_N b_k/Z$. Their arithmetic mean is one and their
mean cube tends to one. The identity
\[
 a^3-1-3(a-1)=(a-1)^2(a+2),\qquad a\geq0,
\]
implies $n_N^{-1}\sum_k|a_k-1|\rightarrow0$. Consequently,
\[
 \sum_k\left|\frac1{n_N}-\int_{I_k}\sigma^*(t)\,dt\right|
 \rightarrow0 .
\]
To establish strong convergence of the cell densities, let
$P_{\pi_N}^{0}$ denote the ordinary cellwise averaging operator.
By the definition of $\sigma_{\pi_N}$,
\[
\begin{aligned}
 &\|\sigma_{\pi_N}-P_{\pi_N}^{0}\sigma^*\|_{L^1(0,T^*)}\\
 &\qquad=
 \sum_k\left|
 \frac{1}{n_N}-\int_{I_k}\sigma^*(t)\,dt
 \right|\longrightarrow0.
\end{aligned}
\]
Since $\sigma^*$ is continuous and $|\pi_N|\to0$,
\[
 \|P_{\pi_N}^{0}\sigma^*-\sigma^*\|_{L^1(0,T^*)}
 \longrightarrow0.
\]
The triangle inequality therefore gives
\[
 \|\sigma_{\pi_N}-\sigma^*\|_{L^1(0,T^*)}
 \longrightarrow0.
\]
Together with the vanishing mesh size and the estimate
relating the empirical measure to the cell density, this
also yields
$\mu_{\pi_N}\rightharpoonup\sigma^*(t)\,dt$.
This completes the proof.
\end{proof}

\begin{remark}
The result concerns the local value $V_{N,\delta}$. It gives
the expansion for the global difference $V_N-V^*$ when
$V_{\rm ref}=V^*$ and global sampled minimizers, or global
$o(N^{-2})$-minimizing sequences, can be localized in the
chosen ball for all sufficiently large $N$. Local coercivity
alone does not establish that localization.
\end{remark}

\begin{remark}
The exponent alone does not distinguish free sampling from
uniform sampling. On a uniform grid,
\eqref{eq:quasi-optimality} gives the leading coefficient
\[
 C_{\rm unif}
 =\frac{(T^*)^2}{24}\int_0^{T^*}q(t)\,dt .
\]
For a free grid, $C_{\rm free}=Z^3/24\leq C_{\rm unif}$,
with strict inequality unless $q$ is constant. Thus the
coefficient and the distribution of the optimized nodes are
two distinct numerical tests of the theory.
\end{remark}

\begin{remark}
If $q$ vanishes, the formal density \eqref{eq:optimal-density}
still makes sense provided $Z>0$, but the uniform relative
comparison between $b_k^3$ and $q(\tau_k)h_k^3$ used above
is no longer available. In particular, the proof does not
establish the same conclusion for isolated zeros without a
separate localization argument. If $q$ vanishes on an interval,
$u^*$ is constant there and refinement on that interval cannot
be inferred from convergence of the controls.
\end{remark}

\subsection{Free terminal time}

A variable horizon must be treated on a common control space.
Write $s=t/T$, $a(s)=u(Ts)$, and define on $[0,1]$
\[
 \widehat{\cJ}(a,T)=J(u,T),\qquad a^*(s)=u^*(T^*s).
\]
Let $\mathcal U_N(1)$ denote the admissible controls
on the normalized interval $[0,1]$ with at most $N$
constant arcs. For sufficiently small $\delta,\varepsilon>0$,
define the local free-time sampled value
\[
 \widehat V_{N,\delta}
 :=
 \inf_{\substack{
 a\in\mathcal U_N(1)\\
 \|a-a^*\|_{L^2(0,1)}\leq\delta\\
 |T-T^*|\leq\varepsilon}}
 \widehat{\cJ}(a,T),
\]
where the time neighbourhood is contained in the
interior of the admissible time interval. The parameter
$\varepsilon$ is fixed independently of $N$.

\begin{theorem}[Free terminal time]
\label{thm:free-terminal-time}
Suppose that the fixed-time hypotheses of
Theorem~\ref{thm:target} hold at $T=T^*$, that
$T^*$ is interior to the admissible time interval,
and that no hard endpoint constraints are imposed.

Assume that $\widehat{\cJ}$ admits a $C^2$ extension
to an open neighbourhood of $(a^*,T^*)$ in
$L^2(0,1;\R^m)\times\R$, with
\[
 D\widehat{\cJ}(a^*,T^*)=0,
\]
and that its joint Hessian is coercive: there exists
$\beta>0$ such that
\[
\begin{aligned}
 &D^2\widehat{\cJ}(a^*,T^*)
 [(w,\theta),(w,\theta)]\\
 &\qquad\geq
 \beta\bigl(\|w\|_{L^2(0,1)}^2+|\theta|^2\bigr)
\end{aligned}
\]
for every $(w,\theta)\in L^2(0,1;\R^m)\times\R$.

Then, for sufficiently small neighbourhoods,
\[
 \widehat V_{N,\delta}-V_{\rm ref}
 =\frac{Z^3}{24N^2}+o(N^{-2}).
\]

Moreover, let $(a_N,T_N)$ be admissible in the
local neighbourhood, with $a_N\in\mathcal U_N(1)$,
and satisfy
\[
 \widehat{\cJ}(a_N,T_N)
 \leq\widehat V_{N,\delta}+o(N^{-2}).
\]
Then
\[
 \|a_N-a^*\|_{L^2(0,1)}
 +|T_N-T^*|=O(N^{-1}).
\]

If $\pi_N$ is the reduced grid in physical time
and $n_N$ its number of arcs, then
\[
 |\pi_N|=O(N^{-2/3}),\qquad
 \frac{n_N}{N}\longrightarrow1.
\]
Furthermore,
\[
 \mu_{\pi_N}\rightharpoonup\sigma^*(t)\,dt,
 \qquad
 \|\sigma_{\pi_N}-\sigma^*\|_{L^1(\R)}
 \longrightarrow0,
\]
where both densities are extended by zero outside
their respective time intervals and $\sigma^*$
is given by \eqref{eq:optimal-density}.
\end{theorem}

\begin{proof}
Write the joint Hessian at $(a^*,T^*)$ as
\[
\begin{aligned}
 &D^2\widehat{\cJ}(a^*,T^*)
 [(w,\theta),(w,\theta)]\\
 &\qquad=
 \langle L_{aa}w,w\rangle
 +2\theta\langle b,w\rangle+d\theta^2,
\end{aligned}
\]
where $b\in L^2(0,1;\R^m)$ and $d>0$.

The implicit function theorem applied to
$\partial_T\widehat{\cJ}(a,T)=0$
gives a $C^1$ map $T=\Theta(a)$ with
$\Theta(a^*)=T^*$. By continuity of the second
derivative, the neighbourhoods can be chosen so
that $\partial_{TT}^2\widehat{\cJ}>0$ throughout
and $\Theta(a)$ belongs to the interior of the
chosen time neighbourhood for every $a$ in
the control neighbourhood.

Consequently, $\Theta(a)$ minimizes the cost
with respect to $T$ on this neighbourhood.
Define the time-reduced functional
\[
 \cJ_{\rm eff}(a)
 :=\widehat{\cJ}(a,\Theta(a)).
\]
The local free-time sampled infimum is therefore
equal to the sampled infimum of $\cJ_{\rm eff}$
over the same control neighbourhood.

The reduced functional is $C^2$, its first derivative
vanishes at $a^*$, and its Hessian there is
\[
 L_{\rm eff}=L_{aa}-d^{-1}(b\otimes b),
 \qquad
 (b\otimes b)w=b\langle b,w\rangle.
\]
Minimizing the joint quadratic form over $\theta$
gives
\[
 \langle L_{\rm eff}w,w\rangle
 \geq\beta\|w\|_{L^2(0,1)}^2.
\]
Since the correction has rank at most one, it
modifies only the compact part of the Hessian.

At fixed $T=T^*$, the multiplication coefficient
in normalized time is
\[
 G_s(s)=T^*G(T^*s).
\]
Hence, defining
$q_s(s)=a^{*\prime}(s)^\top G_s(s)a^{*\prime}(s)$,
we obtain
\[
 q_s(s)=(T^*)^3q(T^*s),
 \qquad
 \int_0^1q_s(s)^{1/3}\,ds=Z.
\]
In particular, $q_s$ is bounded away from zero.

The proof of Theorem~\ref{thm:target} applies
to $\cJ_{\rm eff}$, since it uses only the local
second-order expansion, the multiplication-plus-compact
structure of the Hessian, and the regularity and
interiority of the reference control. It follows that
\[
 \widehat V_{N,\delta}-V_{\rm ref}
 =\frac{Z^3}{24N^2}+o(N^{-2}).
\]

Joint quadratic growth and the near-optimality
condition give
\[
 \|a_N-a^*\|_{L^2(0,1)}
 +|T_N-T^*|=O(N^{-1}).
\]
Moreover, since
\[
 \widehat V_{N,\delta}
 \leq\cJ_{\rm eff}(a_N)
 \leq\widehat{\cJ}(a_N,T_N),
\]
the controls $a_N$ are themselves
$o(N^{-2})$-minimizing for the time-reduced problem.

Let $\widetilde\pi_N$ denote their reduced grids
on $[0,1]$. Theorem~\ref{thm:target} yields
\[
 |\widetilde\pi_N|=O(N^{-2/3}),
 \qquad n_N/N\longrightarrow1,
\]
and strong convergence of the normalized cell
densities to
\[
 \sigma_s^*(s)
 =\frac{q_s(s)^{1/3}}{Z}
 =T^*\sigma^*(T^*s).
\]

Since $T_N\to T^*$ and
$|\pi_N|=T_N|\widetilde\pi_N|$,
the physical grids satisfy the asserted mesh bound.

The physical cell densities are obtained by dilation:
\[
 \sigma_{\pi_N}(t)
 =\frac{1}{T_N}
 \sigma_{\widetilde\pi_N}(t/T_N).
\]
After extension by zero, dilation preserves the
$L^1$ norm under this normalization. Therefore,
\[
\begin{aligned}
 \|\sigma_{\pi_N}-\sigma^*\|_{L^1(\R)}
 &\leq
 \|\sigma_{\widetilde\pi_N}-\sigma_s^*\|_{L^1(\R)}
 \\
 &\quad+
 \left\|
 \frac{1}{T_N}\sigma_s^*(\cdot/T_N)
 -\sigma^*
 \right\|_{L^1(\R)}.
\end{aligned}
\]
The first term tends to zero by the fixed-time
result and the second by continuity of dilations
in $L^1(\R)$ and $T_N\to T^*$.

Finally, the vanishing physical mesh size and
the estimate relating empirical measures to
cell densities imply
$\mu_{\pi_N}\rightharpoonup\sigma^*(t)\,dt$.
\end{proof}

A time penalty $\gamma T$, $\gamma>0$, bounds $T$ on cost
sublevels when the remaining cost is nonnegative. It does
not by itself imply uniqueness of $T^*$, joint coercivity,
or localization of global minimizers on the reference branch.

\subsection{Exact sensitivities of the bilinear flow}

For implementation, write $F(A,h)=e^{hA}$. Its derivative
with respect to the matrix $A$, at fixed $h$, is

\begin{equation}
 D_A F(A,h)[E]
 =\int_0^h e^{(h-s)A}E e^{sA}\,ds .
 \label{eq:frechet-exp}
\end{equation}

Equivalently, this is $D\exp(hA)[hE]$, not
$D\exp(hA)[E]$. The duration derivative is
$\partial_hF(A,h)=Ae^{hA}$. In particular, for the augmented
matrix $\mathcal A(v)$ of \eqref{eq:augmented-matrix}, the
amplitude derivative of the exact update is obtained by setting
\[
 A=\mathcal A(v),\qquad
 E=\partial_{v_j}\mathcal A(v)
 =\begin{bmatrix} A_j & B_{\cdot j}\\ 0&0\end{bmatrix},
\]
where $B_{\cdot j}$ is the $j$th column of $B$ in
\eqref{eq:affine-data}. The same differentiation applies to
the block exponential for the quadratic arc cost, including
the dependence of its cost block on $v$. These formulas provide
derivatives of the actual sampled objective with respect to
amplitudes and durations. They are not needed to replace the
sampled optimizer by a projection: the comparison between those
two objects is the content of
Proposition~\ref{prop:fixed-grid-local-cost}.

\section{The bang-bang case}\label{sec4}

Theorem~\ref{thm:target} describes the
distribution of sampling nodes near a smooth optimal control. A bang-bang optimum has a
different approximation structure. If it has finitely many
switches, its representation becomes exact after finitely many
arcs; the remaining question is how accurately the locations of
those switches can be identified. Throughout this section, a
switch means a change in the control value, not merely a node of
the sampled parametrization.

\subsection{Switching pattern and finite representation}

Let $(u^*,T^*)$ be an optimal pair with $r\geq1$ switches.
Write $0=s_0^*<s_1^*<\cdots<s_r^*<s_{r+1}^*=T^*$
and suppose that
\[
 u^*(t)=a_i
 \quad\text{for a.e. }t\in[s_i^*,s_{i+1}^*),
 \qquad i=0,\ldots,r,
\]
where $a_{i-1}\neq a_i$ for $i=1,\ldots,r$. The ordered
list $\boldsymbol a=(a_0,\ldots,a_r)$ is the switching pattern.
For example, the $a_i$ may be the endpoints of a scalar control
interval or vertices of a box of admissible controls. The
analysis below keeps these arc values fixed and varies their
switching times. It does not assume that every nearby sampled
control has the same pattern.

If $(u^*,T^*)$ is globally optimal and its arc values are
admissible in the sampled problem,
Proposition~\ref{prop:finite-representation} gives
$V_N=V^*$, $N\geq r+1$. If the globally optimal pair is unique up to equality of the
control almost everywhere, every global sampled minimizer has
the same reduced representation. Neither assertion requires
simple switches or a nonsingular Hessian. Conversely, neither
assertion gives an error bound for a computed stationary point.

This distinction also explains why redundant nodes must be
removed before testing for nondegeneracy. If two adjacent cells
carry the same value, moving their common node while keeping
their union fixed changes neither the state trajectory nor
the cost. The location of that node is therefore not identifiable,
even with exact data.

\subsection{The switching-time equations}

We first fix $T=T^*$ and consider the open simplex
$\mathcal S_r(T)=
 \{s\in\R^r:0<s_1<\cdots<s_r<T\}$.
Set $s_0=0$, $s_{r+1}=T$, and denote by $u_s$ the control
with pattern $\boldsymbol a$ and switching vector $s$.
Let $x_s=x[u_s]$ and define the switching-time objective
$j(s)=J(u_s,T)$. For $C^2$ arc costs and terminal cost, $j$ is $C^2$ near $s^*$.
Indeed, the terminal state is a composition of the exact arc
flows \eqref{eq:exact-flow}, with durations $s_{i+1}-s_i$;
the accumulated running cost can be treated as an additional
state. Thus smoothness is required of the map $s\mapsto j(s)$,
not of $s\mapsto u_s$ as an $L^2$-valued map.

In the absence of hard endpoint constraints, let $p_s$ be the
adjoint associated with $u_s$ and the terminal cost $\Phi$.
For $i=1,\ldots,r$, define
\begin{equation}
\begin{aligned}
 F_i(s)={}&H(x_s(s_i),p_s(s_i),a_{i-1})-H(x_s(s_i),p_s(s_i),a_i).
\end{aligned}
\label{eq:bb-switch-map}
\end{equation}
By the switching-time derivative formula of Section~II,
$F_i(s)=\partial_{s_i}j(s)$. Hence $F(s^*)=0$ and
$DF(s^*)=\nabla^2_{ss}j(s^*)$.
The derivative here is the derivative of the \emph{entire}
switching map: changing one switch changes the subsequent state
and, in general, the adjoint at the other switches.

For comparison, suppose that the control is scalar,
$U=[u_-,u_+]$, and the Hamiltonian is affine in the control:
$H(x,p,u)=H_0(x,p)+u\,\varphi(x,p)$.
Then $F_i(s)=(a_{i-1}-a_i)\,
         \varphi(x_s(s_i),p_s(s_i))$.
For a regular switch, the switching function along the reference
extremal crosses zero transversally. This is a statement about
its variation in physical time. Invertibility of $DF(s^*)$ is
a different statement: it concerns the joint variation of all
switching equations with respect to all switching times. A
simple zero should not be used as a substitute for this matrix
condition.

For a vector control and an affine Hamiltonian, the same formula
uses the pairing of $a_{i-1}-a_i$ with the vector of switching
functions. If several components switch simultaneously, that
event is one node for the prescribed pattern. The analysis below
does not establish stability against splitting it into distinct
switches.

\subsection{Local stability on a prescribed pattern}

We quantify the displacement of the switches in terms of the data
perturbation and the residual of the switching equations.

To state precisely what can be inferred from stationarity, let
$\theta\in\R^d$ parametrize smooth perturbations of the data,
with $\theta=0$ denoting the reference problem. The pattern
$\boldsymbol a$ is unchanged. Write $j(s,\theta)$ for the
perturbed objective and $F(s,\theta)=\nabla_s j(s,\theta)$.
A numerical candidate has first-order residual
$\|F(s,\theta)\|$; its objective value alone does not determine
this residual.

\begin{proposition}\label{prop:bb-switch-stability}
Suppose that $s^*\in\mathcal S_r(T)$,
$F(s^*,0)=0$, and $F$ is continuously differentiable near
$(s^*,0)$. Assume that
$ B_*:=D_sF(s^*,0)$ is nonsingular. Then, for all sufficiently small $\theta$,
there is a unique stationary switching vector $s(\theta)$
near $s^*$, and $s(\theta)$ depends continuously
differentiably on $\theta$.

Moreover, there exist a neighbourhood $\mathcal W$ of $s^*$
and a constant $C$, independent of $N$, with the following
property. Let a computed control have reduced pattern
$\boldsymbol a$, switching vector
$s_N=(s_{1,N},\ldots,s_{r,N})\in\mathcal W$, and perturbed
data $\theta_N$ sufficiently close to zero. Set
$\varepsilon_N
 :=\|\theta_N\|+\|F(s_N,\theta_N)\|$.
Then
\begin{equation}
 \max_{1\leq i\leq r}|s_{i,N}-s_i^*|
 \leq C\varepsilon_N .
 \label{eq:switch-stability}
\end{equation}
If $B_*$ is positive definite, the stationary branch consists
of strict local minimizers among controls with the prescribed
pattern.
\end{proposition}

\begin{proof}
Apply the inverse function theorem to the augmented map
$(s,\theta)\mapsto(F(s,\theta),\theta)$.

Its derivative at $(s^*,0)$ is block triangular, with diagonal
blocks $B_*$ and the identity. The local inverse is $C^1$ and
is Lipschitz on a sufficiently small neighbourhood. Taking
the inverse at $(0,\theta)$ gives the stationary branch.
Comparing its values at $(F(s_N,\theta_N),\theta_N)$ and
$(0,0)$ gives \eqref{eq:switch-stability}, after equivalence
of norms in finite dimensions. If $B_*\succ0$, positive
definiteness persists along the branch, and the second-order
sufficient condition gives strict local minimality there.
\end{proof}

The index $N$ in \eqref{eq:switch-stability} labels the sampled
computation. Once $N\geq r+1$, there is no intrinsic
$N^{-1}$ or $N^{-2}$ switching-time error on this pattern.
For exact data and an exact stationary point in $\mathcal W$,
the right-hand side vanishes. With inexact data or an
inexact solve, the error is controlled by the perturbation and
the stationarity residual, not by the number of redundant
nodes available to the solver.

There is also a direct interpretation in control space. At
fixed $T$, if $s$ is close enough to $s^*$ that the intervals
between $s_i$ and $s_i^*$ are pairwise disjoint, then
\begin{equation}
 \|u_s-u^*\|_{L^1(0,T)}
 =\sum_{i=1}^r
   \|a_i-a_{i-1}\|\,|s_i-s_i^*|.
 \label{eq:bb-L1-switch-distance}
\end{equation}
Indeed, the controls differ only on those intervals, and
there they differ by the corresponding jump amplitude.
Thus the switching-time estimate also controls the $L^1$
error of the reconstructed signal. No analogous $L^\infty$
estimate holds: moving a nonzero jump by an arbitrarily
small time retains its full pointwise amplitude difference
on the intervening interval.

\subsection{Free terminal time and endpoint constraints}

For a free terminal time, take $y=(s_1,\ldots,s_r,T)$ and
work in the open set $0<s_1<\cdots<s_r<T$, with $T$ interior
to its admissible range. For fixed terminal time, take $y=s$.
Let $j(y,\theta)$ be the objective and let
$c(y,\theta)=0$ collect the terminal equalities and the
terminal inequalities that are active at the reference
solution. All functions below are state-eliminated: in
particular, the dependence of $c$ on $y$ includes that of
the terminal state.

Let $\lambda$ denote the multipliers of these constraints and
define
\[
 \mathcal L(y,\lambda,\theta)
 =j(y,\theta)+\lambda^{\mathsf T}c(y,\theta).
\]
For active inequalities we use the convention
$c_j\leq0$, $\lambda_j\geq0$. The relevant residual is now
the primal-dual map
\begin{equation}
 \mathcal F(y,\lambda,\theta)=
 \begin{bmatrix}
  \nabla_y\mathcal L(y,\lambda,\theta)\\
  c(y,\theta)
 \end{bmatrix}.
 \label{eq:bb-kkt-map}
\end{equation}
Its switching components are the Hamiltonian differences
\eqref{eq:bb-switch-map}, with the adjoint terminal condition
augmented by the endpoint multipliers. When $T$ is free, its
time component is $\partial_T\mathcal L$, with the interior
switching times held fixed. In the autonomous problem of
Section~II this component is
\[
 H(x(T),p(T),a_r)+\Phi_T(x(T),T)
       +\lambda^{\mathsf T}c_T^{\rm exp}.
\]
Here $c_T^{\rm exp}$ denotes the explicit time derivative of
the original terminal constraint functions at fixed terminal
state; their state dependence is already included in $p(T)$.

\begin{proposition}\label{prop:bb-constrained-stability}
Assume the data are $C^2$ and let $(y^*,\lambda^*)$ satisfy
the reference KKT conditions. Suppose that $D_yc(y^*,0)$
has full row rank and that
$\nabla^2_{yy}\mathcal L(y^*,\lambda^*,0)$ is positive
definite on $\ker D_yc(y^*,0)$. If terminal inequalities
are present, suppose in addition that the active ones have
strictly positive multipliers and the others have strict
slack. Then there is a unique nearby $C^1$ branch of KKT
points on this pattern and active set. For nearby candidates,
\begin{equation}
\begin{aligned}
 &\|y_N-y^*\|+\|\lambda_N-\lambda^*\|\\
 &\qquad\leq C\bigl(\|\theta_N\|
       +\|\mathcal F(y_N,\lambda_N,\theta_N)\|\bigr).
\end{aligned}
\label{eq:bb-kkt-stability}
\end{equation}
In particular, for a free terminal time the estimate controls
both the switching times and $|T_N-T^*|$.
\end{proposition}

\begin{proof}
Put $A=D_yc(y^*,0)$ and
$B=\nabla^2_{yy}\mathcal L(y^*,\lambda^*,0)$.
The derivative of \eqref{eq:bb-kkt-map} with respect to the
primal-dual variables is the bordered matrix
$\begin{bmatrix} B&A^{\mathsf T}\\ A&0\end{bmatrix}$.
If $(d,\nu)$ belongs to its kernel, then $Ad=0$ and
$Bd+A^{\mathsf T}\nu=0$. Multiplication by $d^{\mathsf T}$
gives $d^{\mathsf T}Bd=0$, so positivity on $\ker A$ yields
$d=0$. Full row rank of $A$ then implies $\nu=0$. The
bordered matrix is therefore nonsingular. The argument of
Proposition~\ref{prop:bb-switch-stability}, applied to
$\mathcal F$, gives the branch and the residual estimate.
Strict slack and strict positivity of the active inequality
multipliers persist after sufficiently small perturbations.
\end{proof}

\begin{remark}
For a minimum-time problem with a prescribed terminal state,
$j(y)=T$. The Hessian of the objective itself is then zero;
the terminal constraints cannot be omitted from the stability
test. 
Two tests must be distinguished. Nonsingularity of the bordered
KKT matrix gives local uniqueness and sensitivity of the
stationary primal-dual branch. To certify a strict local
minimum on the prescribed switching pattern, one may instead
verify the sufficient conditions of
Proposition~\ref{prop:bb-constrained-stability}: full row rank
of the active constraint Jacobian, positive definiteness of
the Lagrangian Hessian on its kernel, and strict complementarity
when active inequalities are present. These conditions imply
nonsingularity of the bordered matrix; the converse need not
hold. Hamiltonian matching alone certifies neither terminal
feasibility nor local minimality.

\end{remark}

For numerical purposes, the derivatives in
\eqref{eq:bb-switch-map} and \eqref{eq:bb-kkt-map} can be
evaluated from the exact arc flows of Section~II.
The practical distinction is between verifying a candidate
pattern and discovering one. On a candidate with the correct
ordered arc values, one can report the reduced switching
times, the stationarity and feasibility residuals, and the
conditioning of the switching Jacobian or bordered KKT
matrix. A computed control with additional short arcs carrying
different values has a different reduced pattern:
\eqref{eq:switch-stability} does not justify discarding those
arcs or identifying their nodes with the reference switches.

\input{section5.tex}

\FloatBarrier

\section{Conclusion}\label{sec:conc}

We have established a sharp asymptotic characterization
of optimal sampling grids near smooth interior minimizers
of bilinear optimal control problems. Despite the temporal
coupling induced by the dynamics, the leading sampling
error is determined by the local part of the reduced
Hessian. Under coercivity and uniform positivity of $q$,
near-optimal grids refine endogenously at rate
$O(N^{-2/3})$, exhaust the sampling budget asymptotically,
and their cell densities converge strongly in $L^1$
to $\sigma^*=q^{1/3}/Z$. The sharp $N^{-2}$ cost expansion
provides a constructive criterion for allocating a finite
number of control updates. These properties extend to
free terminal time under joint coercivity, with
$O(N^{-1})$ convergence of the normalized controls and
terminal times. All these conclusions are local.

For finite bang--bang optima, exact representation replaces
asymptotic approximation. The switching-time estimates
establish local sensitivity on prescribed patterns,
including endpoint constraints through the corresponding
KKT system, but do not imply pattern identification.

For Hamiltonian-controlled Lindblad systems with fixed
dissipators, exact pulse propagation preserves complete
positivity and trace. The qubit experiments support the
predicted cost coefficient and sampling density, with
density-based grids closely matching the computed free-grid
costs. Independent reference computations and Hessian
evaluations provide numerical evidence consistent with
the second-order assumptions, without certifying
infinite-dimensional coercivity or global optimality.

Future work includes hard endpoint constraints in the smooth
case, degeneracy of $q$, mixed and singular arcs, switching
pattern identification, control-dependent dissipators,
and sampling design from approximate reference solutions.
Koopman-based bilinearization \cite{Goswami2022-ep}
also offers an extension to nonlinear control-affine
systems. Exact finite-dimensional realizations fall within
our framework under the stated hypotheses, whereas truncated
models require additional estimates on model error and
stability of the reference minimizer and reduced Hessian.

\end{document}

%% file: section5.tex

\section{Free Sampling Grids for Lindblad Quantum Dynamics}
\label{sec:lindblad}
\label{sec5}

We consider a dissipative qubit with two coherent controls and a
fixed dissipator. This example compares the optimized pulse grid
with a uniform grid and a grid constructed from the asymptotic
density. It tests the cost rate and its leading coefficient
separately from the distribution of the sampling times.

\subsection{Quantum model and tracking objective}

With $\hbar=1$, the density operator satisfies
\begin{equation}
\begin{aligned}
 \dot\rho={}&-\mathrm{i}[H(u),\rho]+\sum_{\ell=1}^2\left(
 L_\ell\rho L_\ell^\dagger
 -\tfrac12\{L_\ell^\dagger L_\ell,\rho\}\right),
\end{aligned}
\label{eq:quantum-master}
\end{equation}
where $\{A,B\}=AB+BA$ and
\begin{equation}
 H(u)=\tfrac12(\omega\sigma_z+u_1\sigma_x-u_2\sigma_y).
 \label{eq:quantum-H}
\end{equation}
We use
\begin{equation}
\begin{aligned}
 \sigma_x&=\begin{bmatrix}0&1\\1&0\end{bmatrix},
 &\sigma_y&=\begin{bmatrix}0&-\mathrm{i}\\\mathrm{i}&0\end{bmatrix},&
 \sigma_z&=\begin{bmatrix}1&0\\0&-1\end{bmatrix},
\end{aligned}
\label{eq:quantum-pauli}
\end{equation}
and the jump operators
\begin{equation}
 L_1=\sqrt{\gamma_1}\begin{bmatrix}0&0\\1&0\end{bmatrix},
 \qquad L_2=\sqrt{\gamma_2/2}\,\sigma_z.
 \label{eq:quantum-jumps}
\end{equation}
The rates are already included in these operators.
In the convention of \eqref{eq:quantum-pauli}, $L_1$ transfers
population from the first basis state to the second, towards the
south pole of the Bloch sphere. The minus sign multiplying
$u_2\sigma_y$ in \eqref{eq:quantum-H} fixes the orientation of
the second control axis.

Write $\rho=(I_2+r_x\sigma_x+r_y\sigma_y+r_z\sigma_z)/2$.
The physical Bloch vector $r=(r_x,r_y,r_z)^{\mathsf T}$ satisfies
$\|r\|\leq1$. With $\kappa=\gamma_1/2+\gamma_2$, the master
equation becomes
\begin{equation}
\begin{aligned}
 \dot r_x&=-\kappa r_x-\omega r_y-u_2r_z,\\
 \dot r_y&=\omega r_x-\kappa r_y-u_1r_z,\\
 \dot r_z&=u_2r_x+u_1r_y-\gamma_1r_z-\gamma_1.
\end{aligned}
\label{eq:quantum-bloch-ode}
\end{equation}
Thus \eqref{eq:bilinear} applies with $x=r$, $B=0$, and
\begin{equation}
 A_0=\begin{bmatrix}
 -\kappa&-\omega&0\\\omega&-\kappa&0\\0&0&-\gamma_1
 \end{bmatrix},\qquad
 b_0=\begin{bmatrix}0\\0\\-\gamma_1\end{bmatrix},
 \label{eq:quantum-affine-data}
\end{equation}
\begin{equation}
 \begin{aligned}
 A_1=\begin{bmatrix}0&0&0\\0&0&-1\\0&1&0\end{bmatrix},
 \quad
 A_2=\begin{bmatrix}0&0&-1\\0&0&0\\1&0&0\end{bmatrix}.
 \end{aligned}
 \label{eq:quantum-control-data}
\end{equation}
The parameters are $\omega=1$, $\gamma_1=0.2$, and
$\gamma_2=0.1$, so that $\kappa=0.2$.

We start at $r_0=(1,0,0)^{\mathsf T}$ and penalize deviation
from $r_{\mathrm d}=(0,0,1)^{\mathsf T}$. The target is opposed
to the dissipative equilibrium. No hard terminal equality is
imposed: approaching the target is balanced against control
effort and duration. In the notation of Section~II, the cost is
\begin{equation}
\begin{aligned}
 J(u,T)={}&\tfrac12 e(T)^{\mathsf T}S e(T)\\
 &+\int_0^T\left(
 \tfrac12 e^{\mathsf T}Qe+\tfrac12 u^{\mathsf T}Ru+\gamma
 \right)dt,
\end{aligned}
\label{eq:quantum-cost}
\end{equation}
where $e=r-r_{\mathrm d}$ and
\begin{equation}
 \begin{aligned}
 Q&=20I_3,\qquad R=2I_2,\\
 S&=20I_3,\qquad\gamma=0.5.
 \end{aligned}
 \label{eq:quantum-weights}
\end{equation}
The terminal time is free. The term $\gamma T$ bounds duration
on cost sublevels, since $J(u,T)\geq\gamma T$; it does not by
itself establish an interior minimizing time or joint coercivity.

\subsection{Exact transcription and numerical reference}

For $z=(r^{\mathsf T},1)^{\mathsf T}$ and a constant pulse $v$,
the augmented generator is
\begin{equation}
 \mathcal A_{\mathrm L}(v)=
 \begin{bmatrix}
 -0.2&-1&-v_2&0\\
 1&-0.2&-v_1&0\\
 v_2&v_1&-0.2&-0.2\\
 0&0&0&0
 \end{bmatrix}.
 \label{eq:quantum-augmented}
\end{equation}
The affine drift is included in the last column and must not
be added again. On each interval,
\begin{equation}
 z_{k+1}=e^{h_k\mathcal A_{\mathrm L}(v_k)}z_k.
 \label{eq:quantum-exact-update}
\end{equation}
Equivalently, $\rho_{k+1}=e^{h_k\mathcal L_{v_k}}\rho_k$.
Each such map, and its intra-interval evolution, is completely
positive and trace preserving in exact arithmetic.

Define
\begin{equation}
 \mathcal Q_{\mathrm L}(v)=
 \begin{bmatrix}
 Q&-Qr_{\mathrm d}\\
 -r_{\mathrm d}^{\mathsf T}Q&
 r_{\mathrm d}^{\mathsf T}Qr_{\mathrm d}+v^{\mathsf T}Rv
 \end{bmatrix},
\end{equation}
and let $W_{\mathrm L}(h,v)$ be the integral in
\eqref{eq:arc-cost-matrix} with $\mathcal A_{\mathrm L}$ and
$\mathcal Q_{\mathrm L}$. The exact sampled objective is
\begin{equation}
\begin{aligned}
 J_N(\boldsymbol v,\boldsymbol h)
 ={}&\tfrac12 e_N^{\mathsf T}Se_N
 +\tfrac12\sum_{k=0}^{N-1}z_k^{\mathsf T}
 W_{\mathrm L}(h_k,v_k)z_k\\
 &+\gamma\sum_{k=0}^{N-1}h_k,\qquad e_N=r_N-r_{\mathrm d}.
\end{aligned}
\label{eq:quantum-sampled-cost}
\end{equation}
The matrix integral is evaluated by the block-exponential
construction of Section~II. The control contribution
$h_kv_k^{\mathsf T}Rv_k/2$ is already included in $W_{\mathrm L}$.

The numerical sweep uses $N=3,\ldots,30$. In the free-grid
computations, pulse amplitudes and durations are optimized
jointly, with $v_k\in[-50,50]^2$, $h_k\in[0.01,1.0]$~s,
and $T=\sum_k h_k$. These duration bounds belong to the
finite numerical implementation; a fixed positive lower
bound is not imposed in the asymptotic analysis of Section~III.
The supplied rounded free-grid nodes give durations between
approximately $0.0124$ and $0.23332$~s over this sweep,
strictly inside the reported implementation bounds.

All three discrete variants are solved in MATLAB using
\texttt{fmincon} with the sequential quadratic programming
algorithm \texttt{sqp} and default finite-difference gradients.
The block exponentials are evaluated with \texttt{expm}; the
computed cost matrices are symmetrized as
$W_k\leftarrow(W_k+W_k^{\mathsf T})/2$.
Table~\ref{tab:quantum-solver-settings} gives the stopping
tolerances and iteration limits used in every discrete run.
Only box constraints are supplied to the optimizer; the state
equation is eliminated by exact arc propagation.

The free-grid initialization uses $h_k^{(0)}=0.1$~s, hence
$T^{(0)}=0.1N$~s. The initial control values are sampled from
the profile
\[
 u_1^{(0)}(t)=0.5\sin(2\pi t/T^{(0)}),\quad
 u_2^{(0)}(t)=0.5\cos(2\pi t/T^{(0)}).
\]
The same sinusoidal profile is used to initialize the other
two variants on their respective initial grids. The uniform
and density-based parameterizations are specified below.

\begin{table}[t]
\centering
\footnotesize
\setlength{\tabcolsep}{4pt}
\begin{tabular}{@{}ll@{}}
\toprule
Parameter & Value\\
\midrule
\multicolumn{2}{l}{
\textit{Discrete optimization: \texttt{fmincon}}}\\
Algorithm / gradients & SQP / finite differences\\
Optimality / step tolerance & $10^{-8}$ / $10^{-10}$\\
Maximum iterations & $500$\\
Maximum function evaluations & $5\times10^4$\\
\midrule
\multicolumn{2}{l}{
\textit{Continuous reference: \texttt{bvp4c}}}\\
\texttt{RelTol} / \texttt{AbsTol} & $10^{-3}$ / $10^{-4}$\\
\texttt{NMax} & $10000$\\
Initial / recovery mesh & $100$ / $200$ nodes\\
Continuation steps & $15$ per phase\\
\bottomrule
\end{tabular}
\caption{Optimizer settings.
Tolerances are stopping criteria, not certified
error bounds.}
\label{tab:quantum-solver-settings}
\end{table}

The continuous numerical reference is obtained from the
Pontryagin equations with terminal conditions
$p(T)=S(r(T)-r_{\mathrm d})$ and
$H(r(T),p(T),u(T))=0$.
The boundary value problem is formulated in normalized time
$\tau=t/T\in[0,1]$ and solved with \texttt{bvp4c}, using
the tolerances in Table~\ref{tab:quantum-solver-settings}.
The implementation has four augmented state components,
four costates, and one running-cost accumulator, giving nine
differential equations. The initial mesh has 100 uniform
nodes. A warm start is obtained from the free-grid solution
at $N=30$: the initial time is $\widehat T_{30}$, the state
trajectory is interpolated linearly, the costates are initialized
to the constant terminal-cost gradient at the sampled terminal
state, and the cost accumulator is initialized to zero.

Continuation is performed in two phases. At fixed time
$T=\widehat T_{30}$, 15 steps in $\alpha\in[0,1]$ scale
the bilinear terms from zero to their full values and
interpolate the augmented terminal-cost matrix from $I_4$
to its target value. A second sequence of 15 steps varies
the time-penalty parameter in the transversality condition
from $0.01$ to $0.5$, now allowing the terminal time to vary
with the safeguard $T\geq0.05$~s. If a continuation step
fails, the previous solution is evaluated using \texttt{deval},
remeshed onto 200 uniform nodes by linear interpolation, and
used to retry that step. The reported reference cost and
duration are
\begin{equation}
\begin{aligned}
 J_{\mathrm{ref}}=8.5849681646,\quad 
 T_{\mathrm{ref}}=0.5319081971\,\mathrm{s}.
\end{aligned}
\label{eq:quantum-reference}
\end{equation}

The continuous reference was computed without amplitude bounds;
the tabulated controls have maximum absolute component about
$4.75$, well inside the sampled bounds. This provides a numerical
interiority check, rather than a proof over the entire continuous
trajectory. All computed stationary solutions and objective
values below are treated as numerical approximations, not as
certificates of global optimality.

An independent integration using a cubic-spline interpolation
of the 100 tabulated continuous control values gives a cost
$8.5849681154$, differing from \eqref{eq:quantum-reference}
by approximately $5\times10^{-8}$. This check supports
consistency of the dynamics and cost evaluation; it is not
a bound on the optimization error of the reference.

To further assess the accuracy of the continuous reference,
we independently solve the Pontryagin boundary-value
problem using \texttt{scipy.integrate.solve\_bvp}.
The control is eliminated through the stationarity condition
$u^*=-R^{-1}f_u(r^*,u^*)^\top p^*$,
and the resulting state-adjoint system is solved in
normalized time, treating the terminal time as an
unknown parameter.

Reducing the solver tolerance from $10^{-8}$ to $10^{-10}$
increases the number of adaptive mesh nodes from $503$
to $2148$, while leaving the computed objective and
terminal time unchanged to at least ten decimal places.
The higher-precision reference values are
\begin{equation}
\begin{aligned}
 J_{\mathrm{ref}}^{\mathrm{hp}}
 \simeq 8.5849681154,\quad 
 T_{\mathrm{ref}}^{\mathrm{hp}}
 \simeq 0.5319081367\,\mathrm{s}.
\end{aligned}
\label{eq:quantum-reference-hp}
\end{equation}
The maximum absolute Hamiltonian residual along the
computed extremal decreases from approximately
$7.1\times10^{-11}$ to $2.0\times10^{-13}$.

The differences with respect to the original MATLAB
reference are approximately $4.9\times10^{-8}$ in
the objective and $6.0\times10^{-8}$\,s in the
terminal time. These comparisons support the numerical
accuracy of the reference extremal, although they
do not provide certified error bounds.
For consistency with the original numerical exports,
we retain the reference values in
\eqref{eq:quantum-reference} when reporting the
sampled cost gaps and terminal-time errors.

\begin{figure*}[t]
 \centering
 \includegraphics[width=0.44\textwidth]{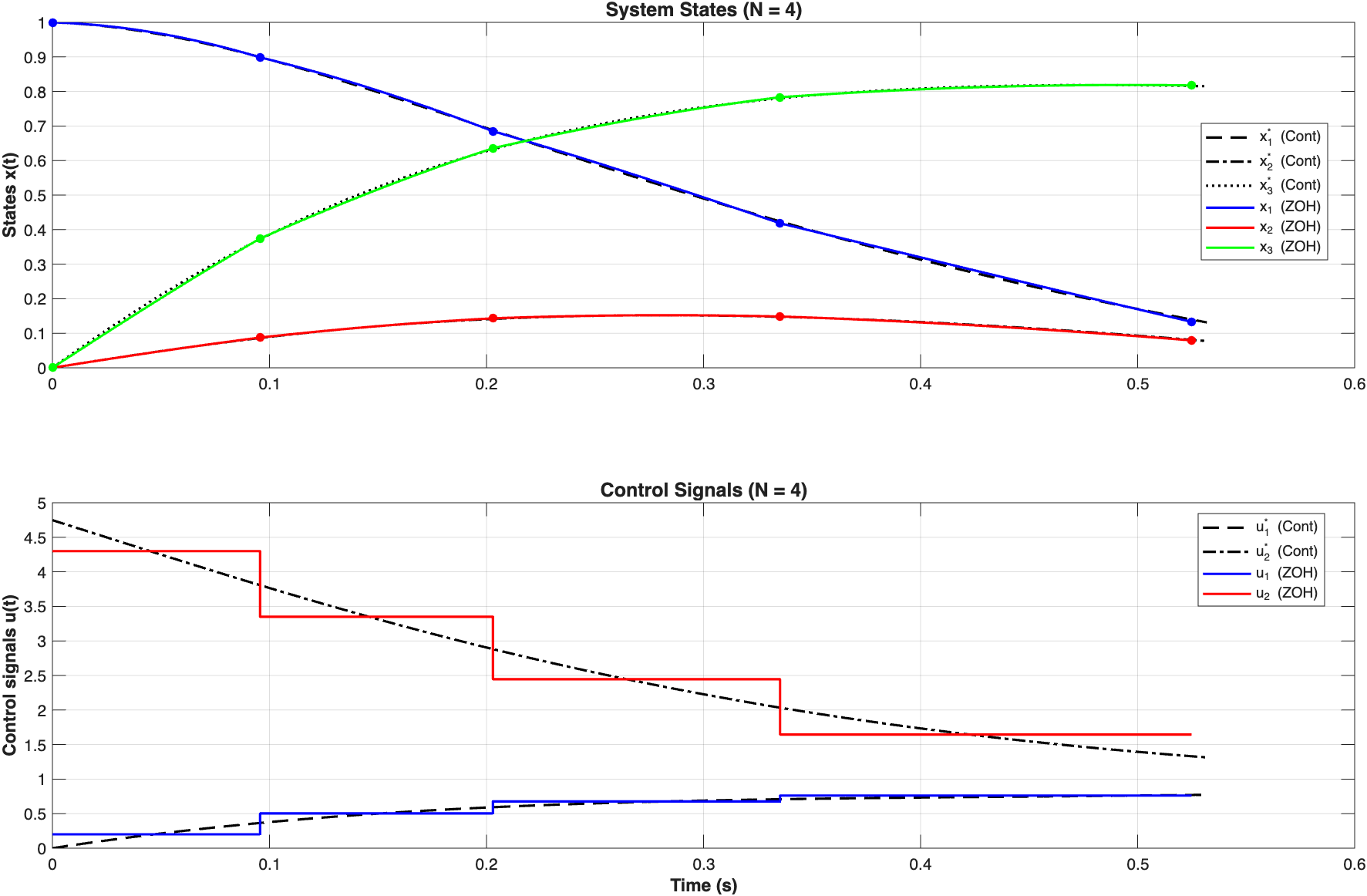}
 \hspace{0.02\textwidth}
 \includegraphics[width=0.44\textwidth]{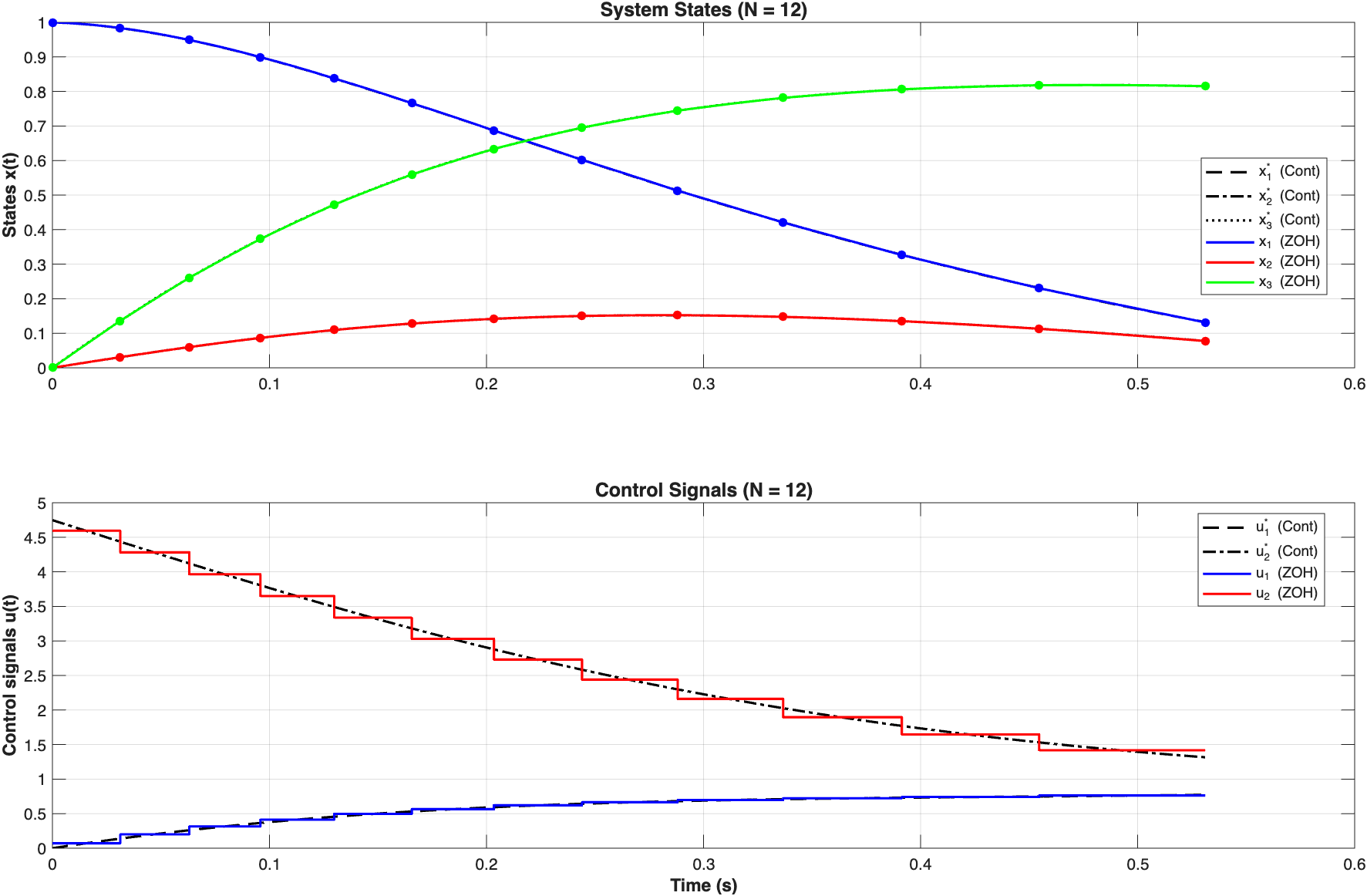}
 \caption{Bloch trajectories and controls
 for $N=4$ (left) and $N=12$ (right). Dashed black curves
 denote the continuous reference; colored curves denote
 sampled solutions. Markers indicate pulse boundaries.
 Time is physical.}
 \label{fig:quantum-trajectories}
\end{figure*}

\input{tables_comparison.tex}

\begin{figure*}[t]
 \centering
 \includegraphics[width=0.42\textwidth]{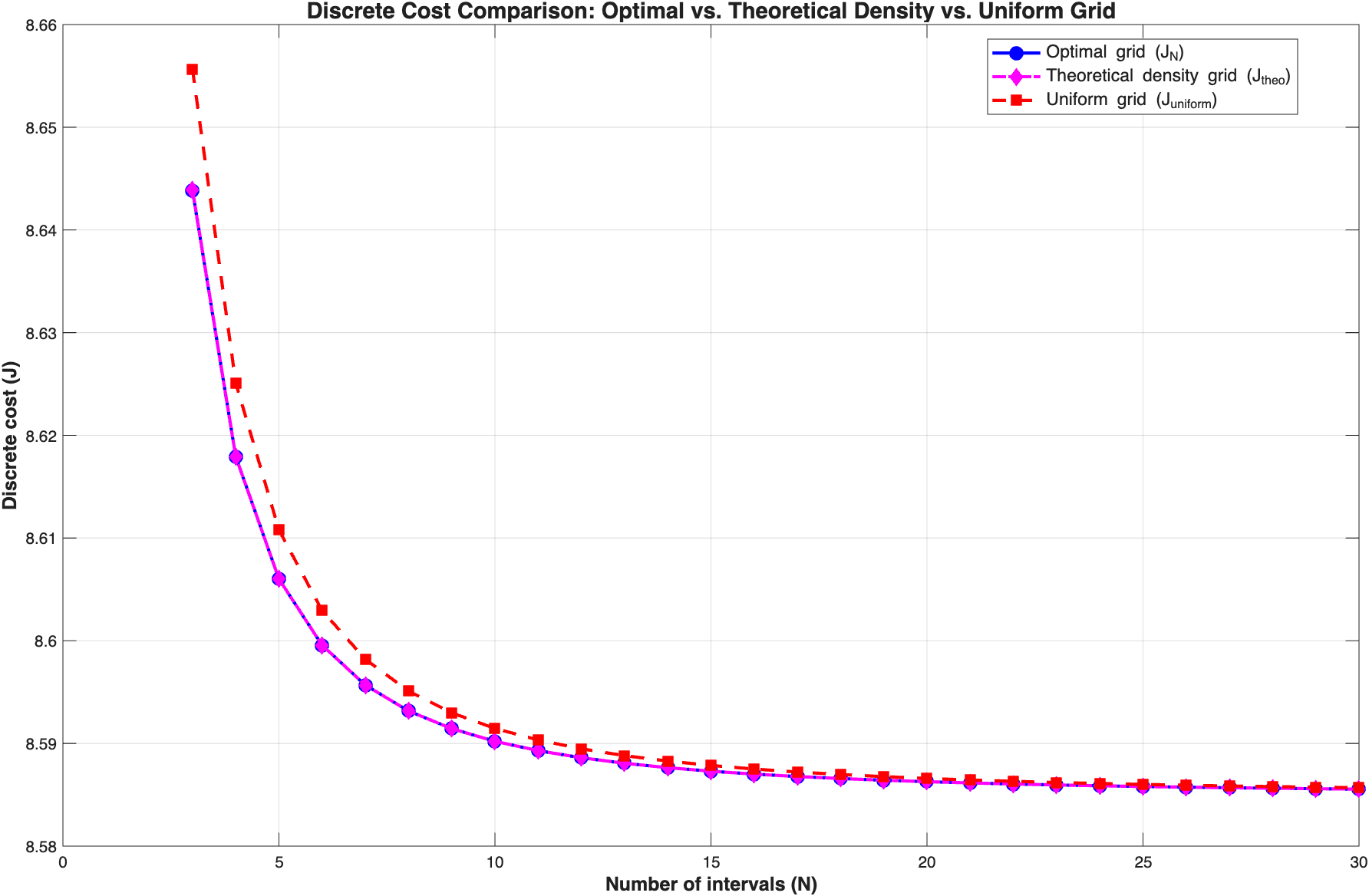}
 \hspace{0.02\textwidth}
 \includegraphics[width=0.42\textwidth]{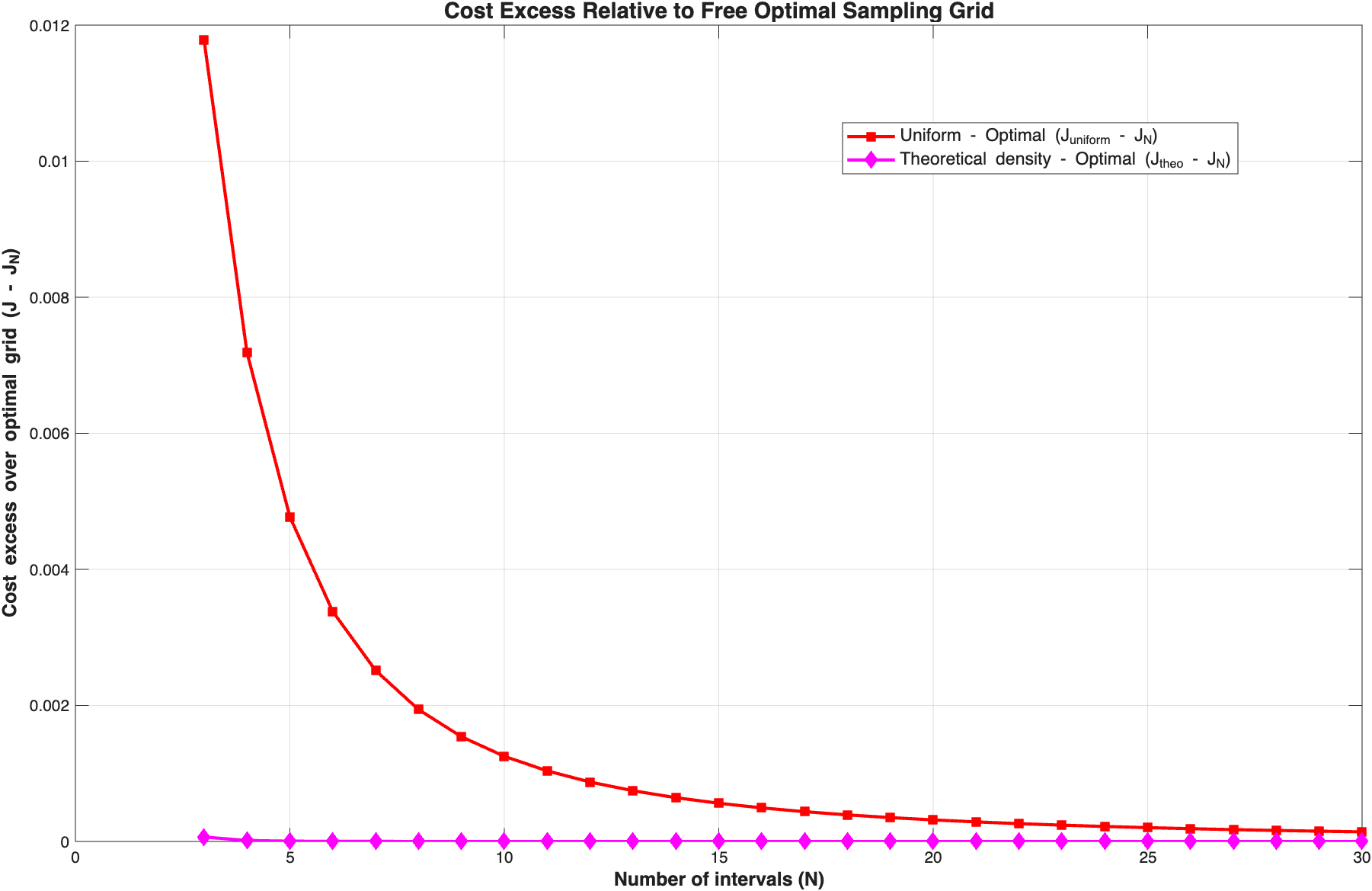}
 \caption{Cost comparison for
 $N=3,\ldots,30$. Left: total objectives.
 Right: excess over the computed free-grid cost.
 ``Optimal'' denotes computed free-grid solutions,
 not certified global minima.}
 \label{fig:quantum-grid-costs}
\end{figure*}

\subsection{Cost coefficient and terminal time}

Figure~\ref{fig:quantum-trajectories} compares the sampled state
trajectories with the smooth reference trajectory and shows
the approximation of the smooth reference control by constant
pulses on nonuniform grids.

The cost and duration comparisons for selected resolutions are
reported in Table~\ref{tab:quantum-convergence}. Here
$\widehat J_N$ and $\widehat T_N$ denote the computed free-grid
cost and duration, and $\Delta_N=\widehat J_N-J_{\mathrm{ref}}$.
The time need not vary monotonically in general; in this example
the reported durations increase towards the reference value.

\input{tables_convergence.tex}

For \eqref{eq:quantum-cost}, $G=R=2I_2$. Thus the quantities
predicted by Section~III are
\begin{equation}
\begin{aligned}
 q(t)&=2\|\dot u^*(t)\|^2,\qquad
 Z=\int_0^{T^*}q(t)^{1/3}\,dt,\\
 \sigma^*(t)&=q(t)^{1/3}/Z,\qquad C_{\mathrm{th}}=Z^3/24.
\end{aligned}
\label{eq:quantum-density-coefficient}
\end{equation}
Evaluation on the continuous numerical reference gives
\begin{equation}
 C_{\mathrm{th}}\simeq0.5233965.
 \label{eq:quantum-Ctheory}
\end{equation}
Reconstructing the derivative independently from the tabulated
controls gives approximately $0.5233967$. The reconstructed
$q$ ranges from about $11.3$ to $242.3$ on the evaluation grid.
These are numerical checks of the density calculation and its
positivity, not verification of all the second-order hypotheses.

Using the independently recomputed reference
\eqref{eq:quantum-reference-hp}, we obtain
\[
 C_{\mathrm{free}}^{\mathrm{hp}}\simeq0.5233963456,
 \qquad
 C_{\mathrm{unif}}^{\mathrm{hp}}\simeq0.6505953315.
\]
The corresponding evaluation of $q$ gives values
between approximately $11.3421$ and $242.2208$.
These results are consistent with the coefficients
and density obtained from the original MATLAB
reference.

The accuracy of the continuous reference is particularly
relevant when assessing scaled excess costs. Defining
$\Delta_N^{\mathrm{hp}}
=\widehat J_N-J_{\mathrm{ref}}^{\mathrm{hp}}$, we have
\[
\begin{aligned}
 N^2|\Delta_N^{\mathrm{hp}}-\Delta_N|
 =N^2|J_{\mathrm{ref}}^{\mathrm{hp}}-J_{\mathrm{ref}}|.
\end{aligned}
\]
For the largest resolution considered here, $N=30$,
this difference is approximately $4.4\times10^{-5}$,
representing less than $0.01\%$ of the predicted
free-grid coefficient. Thus the agreement observed
over the reported numerical sweep is insensitive
to this change of reference at the indicated scale.
For substantially larger values of $N$, the accuracy
of the continuous reference would need to be
reassessed, since a fixed reference error is amplified
by the factor $N^2$.

\begin{figure}[t]
 \centering
 \includegraphics[width=0.78\columnwidth]{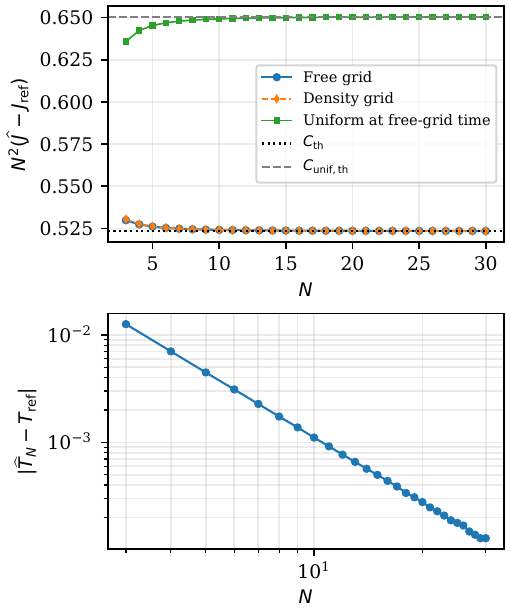}
 \caption{Top: scaled excess costs and
 theoretical coefficients for the three grids.
 The uniform grid uses the free-grid duration.
 Bottom: absolute terminal-time error of the free grid.
 Both comparisons use the numerical reference.}
 \label{fig:quantum-asymptotics}
\end{figure}

The scaled excess cost decreases from about $0.529848$ at $N=3$
to $0.523431$ at $N=30$, close to
\eqref{eq:quantum-Ctheory}. A log--log fit of $\Delta_N$ over
$N=10,\ldots,30$ has slope approximately $-2.001$.
Figure~\ref{fig:quantum-asymptotics} separates the coefficient
comparison from the convergence of the terminal time.

The least-squares fit $\Delta_N\approx C_{\mathrm{fit}}/N^2$
over $N=3,\ldots,30$ gives $C_{\mathrm{fit}}=0.5285324$.
This fit weights the coarse-grid points strongly and must not
be identified with the asymptotic coefficient. Restricting the
fit to $N\geq20$ gives approximately $0.52350$.
The stabilization of $N^2\Delta_N$ is therefore the more direct
comparison with \eqref{eq:quantum-Ctheory}.

\subsection{Free, density-based, and uniform grids}

The density-based grid is constructed from the continuous
reference density. In normalized time its node fractions are
the quantiles of the associated cumulative distribution.
The reported computations also optimize the pulse amplitudes
and give a separate duration $\widehat T_N^{\mathrm{den}}$.
Writing $a_k=\Delta t_k^*/T_{\mathrm{ref}}$ for the fixed
reference cell fractions, this variant uses $h_k=Ta_k$ and
optimizes $T$ in $[\max(0.05,0.01N),N]$~s. Its initial
time is $T^{(0)}=0.1N$~s and $h_k^{(0)}=T^{(0)}a_k$.
This is a bound on the total time, not an individual bound
$h_k\geq0.01$~s on the density-based cells.
 For the uniform comparator, the duration is fixed to
$\widehat T_N$ from the free-grid computation, and only the
amplitudes are optimized. Accordingly,
$\widehat J_N^{\mathrm{unif}}$ is a uniform-grid cost at the
free-grid duration, not a separately optimized free-time
uniform-grid value.

Table~\ref{tab:quantum-comparison} and
Fig.~\ref{fig:quantum-grid-costs} compare the three costs.
The density-based and free-grid values are already close at
small $N$: their differences are about $6.5\times10^{-5}$
for $N=3$ and $1.4\times10^{-5}$ for $N=4$. At higher
resolutions the differences are not resolved by six decimal
places. This numerical agreement is not an assertion of exact
finite-$N$ equality.

For comparison, the leading uniform-grid coefficient predicted
at the reference horizon is
\begin{equation}
 C_{\mathrm{unif,th}}
 =\frac{(T^*)^2}{24}\int_0^{T^*}q(t)\,dt
 \simeq0.6505955.
 \label{eq:quantum-uniform-coefficient}
\end{equation}
At $N=30$, the reported density-based and uniform scaled gaps
are approximately $0.523429$ and $0.650406$, respectively.
The theoretical free-grid coefficient is about $19.5\%$ smaller
than \eqref{eq:quantum-uniform-coefficient}. This percentage
concerns the leading excess cost above the continuous optimum,
not the total objective value. For the uniform computation at
$\widehat T_N$, its agreement with the fixed-reference-time
coefficient is an observed comparison, not an additional
free-time uniform-grid theorem.

The exported density is resolved at 4000 physical times on
$[0,T_{\mathrm{ref}}]$, using \texttt{deval} on a uniform
evaluation grid. Before taking a cube root, $q$ is replaced
by $\max(q,10^{-14})$ as a numerical safeguard.
The integrals defining $Z$, the cumulative density, the two
theoretical cost coefficients, and $D_N$ are evaluated by
trapezoidal quadrature (\texttt{trapz}/\texttt{cumtrapz}).
Density quantiles are obtained by piecewise cubic Hermite
interpolation (\texttt{pchip}) of the inverse cumulative map.
The computed density integral equals one to the displayed
precision, and its values range from about $0.967$ to $2.682$. Thus more updates are allocated to the
earlier part of the pulse sequence. For a free-grid midpoint
$\widehat\tau_{k,N}$, compare distributions on the common
reference horizon using
\[
 \widetilde\tau_{k,N}
 =\frac{T_{\mathrm{ref}}}{\widehat T_N}\widehat\tau_{k,N}.
\]
Let $F_N$ be the empirical cumulative distribution of these
mapped midpoints, with equal weight per reduced cell, and
let $F_{\mathrm{ref}}(t)=\int_0^t\sigma_{\mathrm{ref}}(s)\,ds$. 
To compute this discrepancy, the implementation retains cells
with $h_k>10^{-7}$~s; the retained empirical measure is normalized
to unit mass.

\begin{figure}[t]
 \centering
 \includegraphics[width=0.78\columnwidth]{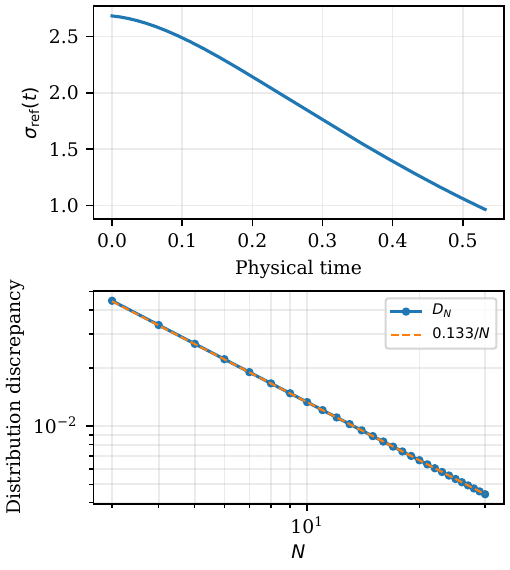}
 \caption{Top: reference sampling density.
 Bottom: cumulative-distribution discrepancy $D_N$.
 The $N^{-1}$ comparison is an observed numerical
 trend, not a theoretically established rate.}
 \label{fig:quantum-density}
\end{figure}

The reported distribution measure is
\begin{equation}
 D_N=\int_0^{T_{\mathrm{ref}}}
       |F_N(t)-F_{\mathrm{ref}}(t)|\,dt.
 \label{eq:quantum-density-error}
\end{equation}
It decreases from approximately $0.04461$ at $N=3$ to
$0.004433$ at $N=30$, with $ND_N$ approximately constant
near $0.133$~s. The equal-weight empirical measure necessarily
retains a finite-cell representation error even on an ideal
quantile grid; $D_N$ should therefore not be interpreted as a
pure optimization error. Figure~\ref{fig:quantum-density}
shows the reference density and the corresponding distribution
discrepancy.


\subsection{Numerical assessment of
second-order coercivity}

The asymptotic results of Section III require coercivity
of the reduced Hessian and, in the free-terminal-time
setting, of the joint Hessian with respect to the control
and the terminal time. Positive definiteness of $R$
alone does not establish these properties. We therefore
perform an independent numerical assessment of the
second variation along the continuous reference
extremal.

In normalized time $s\in[0,1]$, let $(w,\theta)$
denote a perturbation of the control and terminal time,
respectively. The corresponding first variation of
the state satisfies
\[
 y'=T^*A(a^*)y+T^*f_u w+\theta f,
 \qquad y(0)=0,
\]
where the coefficients are evaluated along the
reference extremal in normalized time.

For the tracking objective considered here, the
joint second variation is
\begin{equation}
\begin{aligned}
 &D^2\widehat{\cJ}(a^*,T^*)
 [(w,\theta),(w,\theta)]\\
 &\quad=y(1)^\top Sy(1)\\
 &\qquad+T^*\int_0^1
 \left(
 y^\top Qy+2y^\top H_{ru}w+w^\top Rw
 \right)\,ds\\
 &\qquad+2\theta\int_0^1
 \left(H_r^\top y+H_u^\top w\right)\,ds,
\end{aligned}
\label{eq:quantum-joint-hessian}
\end{equation}
where the Hamiltonian derivatives are evaluated
along the reference state, adjoint, and control.
In particular, $H_u=0$ along the continuous
interior extremal.

To evaluate this quadratic form, we use the
independently recomputed higher-precision reference
extremal described in Section~V-B, with the
objective and terminal time given in
\eqref{eq:quantum-reference-hp}.
Let $M$ denote the number of uniform cells used
to discretize the control perturbations on $[0,1]$.
We use the $L^2$-orthonormal basis
\[
 \varphi_{k,j}(s)=
 \sqrt{M}\,\mathbf{1}_{I_{k,M}}(s)e_j,
\]
where $I_{k,M}=[k/M,(k+1)/M)$,
$k=0,\ldots,M-1$, and $j=1,2$.
Writing
\[
 w(s)=\sum_{k=0}^{M-1}\sum_{j=1}^{2}
 c_{k,j}\varphi_{k,j}(s),
\]
we have $\|w\|_{L^2(0,1)}^2=\|c\|_2^2$.
The time perturbation $\theta$ is left unscaled.

The restriction of
\eqref{eq:quantum-joint-hessian} to this
finite-dimensional space defines a symmetric
matrix $\mathcal H_M$ of dimension $2M+1$.
Its principal control block, denoted by
$\mathcal H_M^{\mathrm{fix}}$, corresponds
to $\theta=0$.
The first-variation equations are integrated
cellwise using the DOP853 method with relative
and absolute tolerances $10^{-11}$ and
$10^{-13}$, respectively.
The quadratic form is assembled using
Gauss--Legendre quadrature.

Table~\ref{tab:quantum-hessian} reports the
smallest eigenvalues of these matrices.
Both remain positive under successive
refinements of the perturbation space.
The reported eigenvalues are also insensitive,
at the displayed precision, to increasing the
quadrature order from four to eight points
per cell.

\begin{table}[t]
\centering
\footnotesize
\setlength{\tabcolsep}{4pt}
\begin{tabular}{@{}rcc@{}}
\toprule
$M$ &
$\lambda_{\min}(\mathcal H_M^{\mathrm{fix}})$ &
$\lambda_{\min}(\mathcal H_M)$\\
\midrule
30  & 1.063807 & 0.673888\\
60  & 1.063792 & 0.673737\\
120 & 1.063789 & 0.673699\\
240 & 1.063789 & 0.673689\\
\bottomrule
\end{tabular}
\caption{Smallest eigenvalues of
the discretized Hessians in normalized time.}
\label{tab:quantum-hessian}
\end{table}

As an independent consistency check, we evaluate
centered second differences of the original
free-time objective along the normalized
eigenvector associated with the smallest
eigenvalue of $\mathcal H_{30}$.
For a perturbation parameter of $3\times10^{-4}$,
the resulting directional second derivative is
approximately $0.673887849$, compared with
$0.673887788$ obtained from the discretized
second variation.

These calculations provide numerical evidence
consistent with the fixed-time and joint
coercivity assumptions of Section III.
In particular, including the terminal-time
direction reduces the observed smallest
eigenvalue, but does not destroy positive
definiteness on the tested perturbation spaces.
The finite-dimensional eigenvalues do not,
however, constitute certified lower bounds
for the spectrum of the infinite-dimensional
Hessian. Establishing such bounds would require
additional operator approximation estimates.

Together, the calculations support the predicted
cost rate, leading coefficient, and allocation
of updates for this smooth example, and provide
numerical evidence consistent with the required
second-order assumptions. They do not constitute
a certificate of infinite-dimensional coercivity
or global minimality. Very small differences
between the density-based and free-grid costs
remain sensitive to solver tolerances and
reference accuracy. The experiment concerns
a smooth control; it is not a numerical test
of switching-pattern identification in the
bang-bang regime.

%% file: tables_comparison.tex
\begin{table*}[t]
\centering
\footnotesize
\setlength{\tabcolsep}{6pt}
\begin{tabular}{rrrrrrr}
\toprule
$N$
& $\widehat J_N$
& $\widehat J_N^{\mathrm{den}}$
& $\widehat J_N^{\mathrm{unif}}$
& $\widehat T_N$ [s]
& $\widehat T_N^{\mathrm{den}}$ [s]
& $D_N$ [s]\\
\midrule
3  & 8.643840 & 8.643905 & 8.655620
   & 0.51932 & 0.51949 & 0.044610\\
4  & 8.617927 & 8.617941 & 8.625115
   & 0.52488 & 0.52495 & 0.033392\\
5  & 8.606009 & 8.606013 & 8.610781
   & 0.52743 & 0.52746 & 0.026681\\
8  & 8.593163 & 8.593163 & 8.595102
   & 0.53017 & 0.53017 & 0.016646\\
10 & 8.590209 & 8.590209 & 8.591461
   & 0.53080 & 0.53080 & 0.013311\\
15 & 8.587296 & 8.587296 & 8.587857
   & 0.53141 & 0.53141 & 0.008869\\
20 & 8.586277 & 8.586277 & 8.586594
   & 0.53163 & 0.53163 & 0.006650\\
30 & 8.585550 & 8.585550 & 8.585691
   & 0.53178 & 0.53178 & 0.004433\\
\bottomrule
\end{tabular}\caption{Three-grid comparison at selected resolutions.
Costs are rounded to six decimal places; coincident entries do not
imply exact equality. The uniform comparator uses $\widehat T_N$.
$D_N$ is reported with additional digits from the MATLAB export.}
\label{tab:quantum-comparison}
\end{table*}

%% file: tables_convergence.tex
\begin{table}[t]
\centering
\footnotesize
\setlength{\tabcolsep}{4pt}
\begin{tabular}{rrrr}
\toprule
$N$ & $\Delta_N$ & $N^2\Delta_N$
& $\widehat T_N$ [s]\\
\midrule
3  & 0.0588720 & 0.529848 & 0.51932\\
4  & 0.0329580 & 0.527328 & 0.52488\\
5  & 0.0210410 & 0.526025 & 0.52743\\
8  & 0.0081946 & 0.524454 & 0.53017\\
10 & 0.0052408 & 0.524080 & 0.53080\\
15 & 0.0023275 & 0.523688 & 0.53141\\
20 & 0.0013089 & 0.523560 & 0.53163\\
30 & 0.0005816 & 0.523431 & 0.53178\\
\bottomrule
\end{tabular} \caption{Computed free-grid convergence. The gap and
duration columns use the supplied tabulated precision.}
\label{tab:quantum-convergence}
\end{table}